\documentclass[12pt]{amsart}
\usepackage{a4wide}
\usepackage{amsmath,amssymb,mathrsfs}
\usepackage{cancel}
\usepackage{xcolor,graphicx,subcaption,placeins}
\usepackage{enumitem}
\usepackage[backend=biber, style=numeric, giveninits=true, sorting=none,
    url=false, isbn=false, eprint=false]{biblatex}
\AtEveryBibitem{%
  \clearfield{language}%
  \clearfield{langid}%
  \clearfield{month}%
  \clearfield{day}%
}
\DeclareFieldFormat[article]{title}{#1}
\DeclareFieldFormat[article]{journaltitle}{\textit{#1}}
\renewbibmacro{in:}{}

\DeclareBibliographyDriver{book}{%
  \usebibmacro{bibindex}%
  \usebibmacro{begentry}%
  \printnames{author}%
  \setunit{\addcomma\space}%
  \printfield{title}%
  \setunit{\addcomma\space}%
  \printfield{edition}%
  \setunit{\addcomma\space}%
  \printlist{publisher}%
  \setunit{\addcomma\space}%
  \printlist{location}%
  \setunit{\addcomma\space}%
  \printfield{year}%
  \usebibmacro{finentry}%
}
\DeclareFieldFormat[book]{title}{\textit{#1}}
\DeclareFieldFormat[incollection,inproceedings]{booktitle}{\textit{#1}}
\allowdisplaybreaks
\setlist[enumerate]{label={\rm(\arabic*)}, leftmargin=28pt, itemsep=3pt}
\setlist[itemize]{label={$\bullet$}, leftmargin=12pt, itemsep=3pt}
  
\newcommand{\cECM}{c_{\mathrm{ECM}}}
\newcommand{\dd}{\mathrm{d}}
\newcommand{\J}{\mathcal J}

\newtheorem{theorem}{Theorem}
\newtheorem{lemma}[theorem]{Lemma}
\newtheorem{proposition}[theorem]{Proposition}
\newtheorem{remark}[theorem]{Remark}
\newtheorem{corollary}[theorem]{Corollary}
\newtheorem{definition}{Definition}
 
\begin{document}

\title[A Cross-Diffusion Model for Pancreatic Morphogenesis]{A Cross-Diffusion Model for Multi-Network Development During Pancreatic Morphogenesis}

\author[P. Nyeng]{Pia Nyeng}
\address{Department of Science and Environment, Roskilde University, Universitetsvej 1, 4000 Roskilde, Denmark}
\email{pnyeng@ruc.dk}
\author[C. Reisch]{Cordula Reisch}
\address{Department of Science and Environment, Roskilde University, Universitetsvej 1, 4000 Roskilde, Denmark}
\email{cordular@ruc.dk}
\author[S. Xhahysa]{Sara Xhahysa}
\address{Institute of Analysis and Scientific Computing, TU Wien, Wiedner Hauptstra\ss e 8--10, 1040 Wien, Austria}
\email{sara.xhahysa@tuwien.ac.at}

\date{December, 14, 2026}

\thanks{The authors acknowledge partial support from the Austrian Science Fund (FWF), grant 10.55776/PAT2687825, and from the Austrian Federal Ministry for Women, Science and Research and implemented by \"OAD, project MULT09/2025. This work has received funding from the European Research Council (ERC) under the European Union's Horizon 2020 research and innovation programme, ERC Advanced Grant NEUROMORPH, no.~101018153.
The work of Cordula Reisch is supported by a Novo Nordisk Foundation grant NNF25OC0105537. Pia Nyeng was supported by a research grant (VIL69255) from VILLUM FONDEN}

\begin{abstract}
We derive a cross-diffusion model for network development during pancreatic morphogenesis. The transport terms are obtained by formal limits from a hydrodynamic description of the motile tips and from an interacting particle system for the deposited tissue, while the reaction terms are introduced phenomenologically. The model describes the formation of ductal and neural networks under two hypotheses for the directed movement of the neural network tips. It includes a singular crowding pressure, which prevents the overlap of networks, and nonlocal interactions within each network. We prove the global existence of nonnegative weak solutions through boundedness-by-entropy first under the endocrine-guided neural hypothesis and then show that the argument extends to the alternative vascular-guided hypothesis. Further, we prove the instability of homogeneous steady states for strong nonlocal attraction, which indicates the possibility of pattern formation. Numerical simulations using finite volume schemes illustrate the qualitative behavior of the model. 
\end{abstract}



\maketitle

\section{Introduction}

Mathematical models are a helpful tool to understand complex systems whose underlying mechanisms are difficult to observe directly. Pancreas development during embryogenesis is an example of such a complex process including the simultaneous development of multiple networks. Moreover, understanding the mechanism may enhance the understanding of pancreas-involving diseases like diabetes mellitus and guide the development of cell and tissue replacement therapy \cite{edlund_developmental_2001}. Recent data showed the formation process of the pancreatic networks with time- and space-resolved data, focusing on the loop formation and closure processes during the growth \cite{raichenko_topological_2026, jackson_real_2023}.
The growth process involves the simultaneous formation of three networks: a neural network, a ductal network, and a vascular network. All three networks entangle with each other during the growth process and may form loops \cite{raichenko_topological_2026}.

In this paper, we regard the dynamics on a mesoscopic level and focus on the collective cell dynamics through organizing principles proposed in \cite{sznurkowska_defining_2018}. We derive a partial differential equation model of reaction--diffusion type, including cross-diffusion, that describes the interactions of cell densities, starting from a hydrodynamic description of the motile tips and from an individual-based description of the structural tissue. The choice of reaction--diffusion equations is motivated by the patterned nature of the pancreas and the successful modeling of similar branching structures like fungi \cite{catellier_mean-field_2021} or cancer \cite{FLC2023}.

\subsection{Biological background}
\label{subsec:bio_background}

The pancreas is a complex organ whose endocrine and exocrine functions depend on the coordinated organization of several cell types. During morphogenesis, ductal, vascular, and neural structures develop in close spatial association. The functionality of the pancreas strongly depends on the pattern formation of the networks, e.g.\ the islets of Langerhans are responsible for endocrine functionality, and while they originate from the embryonic ductal networks, their function depends on contact with the vascular and neuronal networks. 

The vascular network is established before the neural network \cite{raichenko_topological_2026}. 
The interactions between vascular and ductal networks are already established \cite{cleaver_vascular_2012}, but we know very little about the establishment of neuronal networks. 
Therefore, we focus on the formation of the ductal and neural networks and treat the vascular network as an already established structural scaffold.

In the model, each of the two growing networks is described by two variables: the density of its motile tips, which move through the tissue, and the volume fraction occupied by the network that these tips deposit behind them. Together with the prescribed vascular network, the deposited networks fill part of the available space; the remaining free space is occupied by extracellular matrix and mesenchymal cells (hereafter denoted together as ECM). 

\begin{remark}
    We distinguish between biological growth processes and movements and their mathematical description: By movement of tips, we refer to the biological growth process of the structure and not to the movement of  individual cells. 
\end{remark}

The ductal tips move randomly, the motion of the neural tips is guided by signals, and the growth of both networks is limited by the available space, avoiding crowded areas. The variables of the model are summarized in Table~\ref{tab:variables}.

\begin{table}[]
    \caption{Biological terms and their model variables. }
    \centering
    \begin{tabular}{l p{1.5cm}  } 
    \hline
          Meaning &Symbol \\  \hline
      density of motile tips of the ductal network   & $\rho_d$ \\
       volume fraction occupied by the ductal network  & $n_d$ \\
        density of motile tips of the neural network  & $\rho_n$\\
       volume fraction occupied by the neural network & $n_n$\\
       volume fraction occupied by the vascular network & $n_v$ \\
      volume fraction filled with extracellular matrix & $\cECM$ \\
      effective endocrine-associated signal & $\nu$ \\
       guidance potential provided by the vascular network & $\gamma$\\           \hline
    \end{tabular}
    \label{tab:variables}
\end{table}

We present assumptions on the network development during the morphological development which we will model mathematically. Our starting point of modeling is an already established vascular network that provides nutrients and signals regulating ductal branching \cite{raichenko_topological_2026}, whereas the role of the signals during the growth process may change \cite{cleaver_vascular_2012}. The ductal and neural networks grow interactively with the vascular network, forming loops and cycles across systems \cite{raichenko_topological_2026}. The ductal network forms through epithelial transformations \cite{jackson_real_2023}, while the neural network forms through invasion of neural crest cells \cite{agerskov_innervation_2024}. We assume the following formation rules:
\begin{itemize}
    \item the neural ($n_n$) and ductal ($n_d$) networks are generated by randomly moving tips ($\rho_n$, $\rho_d$); the neural tips are subject to directional guidance;
    \item networks only form in locally available space \cite{scianna_review_2013};
    \item ductal branching is favored away from densely occupied central regions;
    \item neural tips $\rho_n$ respond either to an endocrine-associated signal $\nu$ (\textbf{Hypothesis H1}) or to a prescribed vascular-derived guidance field $\gamma$ (\textbf{Hypothesis H2}), see below;
    \item the endocrine-associated signal is produced by the ductal network in the central region of the organ, because endocrine cells derive from and mostly reside in the ducts at this stage and are preferentially found in the central region \cite{jackson_real_2023}.
\end{itemize}

The two hypotheses for the neural guidance read as follows.

 \begin{itemize}   \item[\textbf{H1}] Neural tips follow the gradient of the endocrine-associated signal $\nu$, but the guidance is weakened in densely occupied regions, where little free space is available.
    \item[\textbf{H2}] Neural tips follow the gradient of the prescribed, time-independent guidance potential $\gamma$ provided by the vascular network. 
\end{itemize} 
Thus, under H1 the neural tips are guided towards the central ducts, whereas under H2 they are guided towards the vascular network.

\subsection{The model}
\label{subsec:model_results}

Let $\Omega\subset\mathbb R^d$, $d\le3$, be a bounded domain, $\mathcal J:=\{d,n\}$, and $Q_T:=\Omega\times(0,T)$, and set
\[
    \phi:=n_d+n_n+n_v,
    \qquad
    \cECM:=1-\phi,
    \qquad
    p(\phi):=\alpha_p\frac{\phi}{1-\phi}.
\]
For $j\in\mathcal J$, the five unknowns $\rho_d$, $n_d$, $\rho_n$, $n_n$, $\nu$ satisfy in $Q_T$ the system
\begin{equation}
\label{eq:general_model}
\begin{aligned}
    \partial_t \rho_j & = \nabla \cdot (D_{\rho_j} \nabla \rho_j -\rho_j b_j) + \rho_j R_j, \\
    \partial_t n_j & = \nabla \cdot \bigl(D_{n_j} \nabla n_j + n_j \nabla (V_j * n_j) + n_j \nabla p(\phi)\bigr) + \kappa_{j,g} \rho_j \cECM,\\
\partial_t \nu & = D_\nu \Delta \nu + c_{\nu, g} g(\cECM) n_d - \lambda_\nu \nu,
\end{aligned}
\end{equation}
with no-flux boundary conditions and nonnegative initial data. The tip drift fields and the net growth rates of the tips are
\begin{align} \label{eq:h1h2}
\begin{aligned}
    b_d:=0,
    \qquad
    b_n:=
    \begin{cases}
        \chi_{\mathrm{H1}}\cECM\nabla\nu & \text{under H1},\\
        \chi_{\mathrm{H2}}\nabla\gamma & \text{under H2},
    \end{cases}
\end{aligned}
\end{align}

\[
    R_d:=\kappa_{d,b}g_1(\cECM)n_d-\mu_dg(\cECM),
    \qquad
    R_n:=-\kappa_{n,m}n_n+\kappa_{n,b}\cECM,
\]
where the non-increasing function $g:[0,1]\to[0,1]$ is large in the dense center of the organ, where little free space is available, and $g_1:=1-g$; the convolution $V_j*n_j$ over $\Omega$ is defined in \eqref{eq:convolution_definition}. The ductal tips are not guided, which is expressed by $b_d=0$; the hypotheses H1 and H2 only concern the neural drift $b_n$. The model is derived, and all its terms are explained, in Section~\ref{sec:modeling}. Through the pressure $p(\phi)$, the flux of each structural network depends on the gradients of both structural fractions, so that the system is of cross-diffusion type.

\subsection{Main results}
\label{subsec:main_results}

We establish two analytical results for the pancreatic morphogenesis model. First, we prove the global existence of weak solutions under Hypothesis H1 and show that the existence result extends to Hypothesis H2.
Second, we derive sufficient linear instability criteria of a biologically relevant homogeneous steady state and identify the mechanisms leading to the growth of spatial perturbations and thereby to spatial symmetry breaking.

We impose the following assumptions.

\medskip
\noindent
\textbf{(A1) Domain.}
The domain $\Omega\subset\mathbb R^d$, $d\le3$, is bounded and connected,
with $\partial\Omega\in C^2$.

\medskip
\noindent
\textbf{(A2) Diffusion coefficients and prescribed vascular network.}
For $j\in\mathcal J$,
\[
D_{\rho_j}>0,\quad D_{n_j}>0, \quad D_\nu>0, \quad \alpha_p>0.
\]
All reaction and taxis coefficients are nonnegative. Moreover, for some $\eta_v>0$
\begin{equation*}
n_v\in W^{1,\infty}(\Omega),
\qquad
0\le n_v\le1-\eta_v
\quad\text{a.e. in }\Omega.
\end{equation*}

\medskip
\noindent
\textbf{(A3) Interaction kernels and regulatory function.}
For $j\in\mathcal J$,
\[
V_j\in W^{1,\infty}(\Omega-\Omega).
\]
Furthermore,
\[
g\in W^{1,\infty}([0,1]),
\qquad
0\le g\le1,
\qquad
g'\le0
\quad\text{a.e. in }(0,1),
\qquad
g_1:=1-g.
\]
Here, $\Omega - \Omega := \{ x-y: x,y \in \Omega \}$ denotes the set of spatial displacements on which $V_j(x-y)$ is evaluated. 

\medskip
\noindent
\textbf{(A4) Initial data.}
For $j\in\mathcal J$,
\[
\rho_j^0\in L^2(\Omega),
\qquad
\rho_j^0\ge0,
\qquad
n_j^0\in L^\infty(\Omega),
\qquad
n_j^0\ge0.
\]
Moreover,
\[
\nu^0\in W^{2,q}(\Omega)\ \text{for some } q>d+2,
\qquad
\nabla\nu^0\cdot\mathbf n=0\ \text{on }\partial\Omega,
\qquad
\nu^0\ge0,
\]
where $\mathbf n$ is the outward unit normal to $\partial\Omega$, and there exists $\theta_0>0$ such that
\begin{equation*}
n_d^0+n_n^0+n_v
\le1-\theta_0
\quad\text{a.e. in }\Omega.
\end{equation*}

For the system with hypothesis H1, define the tip drift fields
\begin{equation*}
b_d:=0,
\qquad
b_n:=\chi_{\mathrm H1}\cECM\nabla\nu,
\end{equation*}
and the reaction functions 
\begin{equation*}
R_d:=
\kappa_{d,b}g_1({\cECM})n_d
-\mu_dg({\cECM}),
\qquad
R_n:=
-\kappa_{n,m}n_n
+\kappa_{n,b}{\cECM}.
\end{equation*}
For $j\in\mathcal J$, we use the convention
\[
(V_j*n_j)(t,x)
:=
\int_\Omega V_j(x-y)n_j(t,y)\,dy
\]
and define the structural fluxes by
\begin{equation*}
J_j:=
D_{n_j}\nabla n_j
+n_j\nabla(V_j*n_j)
+n_j\nabla p(\phi).
\end{equation*}
\begin{definition}[Weak solution]
\label{def:weak-solution}
Let $T>0$. A weak solution of the H1 system \eqref{eq:H1_system} on $[0,T]$ is a quintuple
\[
(\rho_d,n_d,\rho_n,n_n,\nu)
\]
such that, for every $j\in\mathcal J$,
\begin{align*}
\rho_j
&\in
L^\infty(0,T;L^2(\Omega))
\cap
L^2(0,T;H^1(\Omega)),
\qquad
&\partial_t\rho_j
\in
L^2(0,T;H^1(\Omega)'),
\\
n_j
&\in
L^\infty(Q_T)
\cap
L^2(0,T;H^1(\Omega)),
\label{eq:reg-n}
\qquad
& \partial_tn_j
\in
L^2(0,T;H^1(\Omega)').
\end{align*}
Furthermore,
\begin{align*}
\nu
&\in
L^\infty(Q_T)
\cap
L^2(0,T;H^1(\Omega)),
\qquad
&\partial_t\nu
\in
L^2(0,T;H^1(\Omega)'),
\\
p(\phi)
&\in
L^2(0,T;H^1(\Omega)).
\end{align*}
The functions satisfy
\[
\rho_j,n_j,\nu\ge0
\quad\text{a.e. in }Q_T,
\qquad
0\le\phi<1
\quad\text{a.e. in }Q_T.
\]

For every
\[
\psi\in C^1([0,T]\times\overline\Omega),
\qquad
\psi(T,\cdot)=0,
\]
and every $j\in\mathcal J$,
\begin{align}
-\int_{Q_T}\rho_j\partial_t\psi\,dx\,dt
-\int_\Omega\rho_j^0\psi(0)\,dx
+
\int_{Q_T}
\left(
D_{\rho_j}\nabla\rho_j-\rho_jb_j
\right)\cdot\nabla\psi\,dx\,dt
&=
\int_{Q_T}\rho_jR_j\psi\,dx\,dt,
\label{eq:weak-rho}
\\
-\int_{Q_T}n_j\partial_t\psi\,dx\,dt
-\int_\Omega n_j^0\psi(0)\,dx
+
\int_{Q_T}J_j\cdot\nabla\psi\,dx\,dt
&=
\kappa_{j,g}
\int_{Q_T}\rho_j \cECM \,\psi\,dx\,dt,
\label{eq:weak-n}
\end{align}
and
\begin{align}
-\int_{Q_T}\nu\partial_t\psi\,dx\,dt
-\int_\Omega\nu^0\psi(0)\,dx
+
D_\nu\int_{Q_T}\nabla\nu\cdot\nabla\psi\,dx\,dt
=
\int_{Q_T}
\bigl[c_{\nu,g}g(\cECM)n_d-\lambda_\nu\nu\bigr]\psi\,dx\,dt.
\label{eq:weak-nu}
\end{align}
\end{definition}

The total no-flux boundary conditions are encoded in
\eqref{eq:weak-rho}--\eqref{eq:weak-nu}. Moreover, the regularity in
Definition~\ref{def:weak-solution} and the Lions--Magenes theorem
\cite{LionsMagenes1972} imply
\[
u\in C([0,T];L^2(\Omega))
\quad \text{ for } \quad
u\in\{\rho_d,n_d,\rho_n,n_n,\nu\}.
\]
Hence the initial data are attained strongly in $L^2(\Omega)$.
\begin{theorem}[Global existence of weak solutions]
\label{thm:global_existence_H1}
Let \textnormal{(A1)--(A4)} hold. Then, for every $T>0$, the H1 system
\eqref{eq:H1_system} admits at least one weak solution in the sense of
Definition~\ref{def:weak-solution}.
\end{theorem}
\noindent\textit{Idea of the proof.}
The proof is based on an entropy-variable formulation of the structural subsystem. 
The main analytical difficulties are the singular pressure $p(\phi)$ at full structural occupancy, the spatially variable admissible set caused by the prescribed vascular field $n_v(x)$, and the nonlocal interaction fluxes in the structural equations. A strictly convex entropy and its pointwise inverse map enforce the volume-filling constraint at the regularized level.
The entropy estimate then yields a weighted gradient bound, from which we derive $L^2(Q_T)$-bounds for $\nabla n_d$, $\nabla n_n$, and $\nabla p(\phi)$. The pressure-mean estimate then supplies the missing $L^2$ bound for $p(\phi)$.
We then construct time-discrete regularized
solutions, combine these estimates with standard parabolic bounds for the
tip and signal equations, and pass to the limit by compactness. The singular
entropy finally ensures that $\phi<1$ almost everywhere.

\begin{corollary}[Global existence under hypothesis H2]
\label{cor:H2}
Assume \textnormal{(A1)--(A4)} and, in addition,
\[
\gamma\in W^{1,\infty}(\Omega).
\]
Then the conclusion of Theorem~\ref{thm:global_existence_H1} remains valid for the H2 system with the neural drift flux in the weak formulation \eqref{eq:weak-rho} replaced by
\[
-\chi_{\mathrm H2}\rho_n\nabla\gamma.
\]
\end{corollary}
\begin{theorem}[Linear instability]\label{StabilityAnalysis}
Let \textnormal{(A1)--(A3)} hold.
Assume that $n_v\equiv n_{v0}$ is spatially constant, that $\lambda_\nu>0$ and $g\in C^1([0,1])$, and that
\begin{equation}\label{eq:kernel-ass}
V_j(x)=V_j(-x),\qquad \mathcal K_j1=\mathrm{const}\ \text{in }\Omega,
\qquad j\in\J,
\end{equation}
where
\begin{equation*}
(\mathcal K_jz)(x):=\int_\Omega V_j(x-y)z(y)\,\dd y.
\end{equation*}
Then the homogeneous steady state $\mathbf u_0$ of the H1 system in \eqref{eq:HSS} is linearly unstable whenever one of the reaction--diffusion growth rates in \eqref{eq:growth} is positive,  or the structural quadratic form \eqref{eq:Q} admits a negative direction on $L_0^2(\Omega)\times L_0^2(\Omega)$. In the latter case, the unstable perturbation is nonconstant and mass-preserving, and the instability therefore breaks spatial symmetry.
\end{theorem}

\noindent\textit{Idea of the proof.}
We linearize the system with the H1 hypothesis around the homogeneous steady state. The
local reaction--diffusion components are analyzed by the Neumann
eigenmodes, while the nonlocal structural subsystem is characterized
variationally through its quadratic form. A negative structural direction
produces a growing nonconstant perturbation and hence linear symmetry
breaking.

\begin{remark}\label{rem:kernel-ass}
The condition $\mathcal K_j1=\mathrm{const}$ in \eqref{eq:kernel-ass} ensures that spatially homogeneous structural densities generate no nonlocal drift, so that $\mathbf u_0$ is a steady state. It is an additional assumption and does not follow from the symmetry of $V_j$. On a bounded domain, it is restrictive: it holds, for instance, if $\Omega$ is a rectangle and $V_j$ is periodic with the side lengths of $\Omega$ as periods, whereas a Gaussian kernel truncated to $\Omega$ does not preserve constants near $\partial\Omega$.
\end{remark}

\medskip

\section{Mathematical modeling of pancreatic network development}
\label{sec:modeling}

In this section, we construct a macroscopic model of pancreatic network development, starting from a hydrodynamic description of the motile tips and from an individual-based description of the structural tissue. The construction is motivated by the multiscale framework for growing biological networks developed in \cite{FLC2023}; an overview of mathematical models for vascular networks is given in \cite{scianna_review_2013}. Both the ductal and the neural network, indexed by $j\in\mathcal J=\{d,n\}$, are modeled through a tip-driven growth mechanism, in which motile tips migrate through the tissue and deposit the corresponding structural network, while the vascular network is a prescribed scaffold. Throughout, $\Omega\subset\mathbb R^d$, $d\le3$, is a bounded domain with outward unit normal $\mathbf n$.

The construction proceeds in three steps. First, the transport of the tips is described by balance laws of mass and momentum, and the transport of the structural tissue by an interacting particle system. Second, we perform the formal strong-friction limit for the tips and the formal mean-field limit for the structural tissue, which yield drift--diffusion equations (Sections~\ref{subsec:tips} and~\ref{subsec:tissue}). Third, the biological processes of branching, anastomosis, tip exhaustion, deposition, and signal production are added as reaction terms at the level of the resulting diffusion model (Section~\ref{subsec:specification}). In contrast to the transport terms, the reaction terms are not derived; they are phenomenological and based on the assumptions formulated in Section~\ref{subsec:bio_background}.

\subsection{Tip dynamics and strong-friction limit}
\label{subsec:tips}

For each network $j\in\mathcal J$, we describe the motile tips by their density $\rho_j(t,x)\ge0$ and their mean velocity $U_j(t,x)\in\mathbb R^d$, which satisfy the balance laws of mass and momentum
\begin{equation}
\label{eq:fluid_tips}
\left\{
\begin{aligned}
    &\partial_t\rho_j+\nabla\cdot(\rho_jU_j)=0,\\
    &\partial_t(\rho_jU_j)+\nabla\cdot(\rho_jU_j\otimes U_j)+\nabla(K_j\rho_j)
    =\chi_j\rho_jG_j-\beta_j\rho_jU_j .
\end{aligned}
\right.
\end{equation}
Here $\beta_j>0$ is a friction coefficient, $\chi_j\ge0$ is the guidance sensitivity, and $G_j=G_j(t,x)\in\mathbb R^d$ is the directional guidance field acting on the tips of network $j$. The term $-\beta_j\rho_jU_j$ describes velocity relaxation due to friction with the surrounding tissue, and the pressure term $\nabla(K_j\rho_j)$ accounts for the random fluctuations in tip motion; the constant $K_j>0$ is the variance of each component of the velocity fluctuations, consistently with the constant random-motility coefficient of the macroscopic model. Hydrodynamic models of this type, with friction and a chemotactic force, have been used to describe the formation of vascular networks \cite{Gamba2003}.

\begin{remark}[Individual-based origin]
\label{rem:microscopic}
System~\eqref{eq:fluid_tips} is the macroscopic counterpart of the stochastic description of tip motion
\begin{equation}
\label{eq:SDE_tips}
    \dd X_{i,j}^t=V_{i,j}^t\,\dd t,
    \qquad
    \dd V_{i,j}^t=\bigl(\chi_jG_j(t,X_{i,j}^t)-\beta_jV_{i,j}^t\bigr)\dd t+\sigma_j\,\dd B_{i,j}^t,
\end{equation}
where $X^t_{i,j}$ and $V^t_{i,j}$ denote position and velocity of tip $i$, $B_{i,j}$ are independent Brownian motions, and $\sigma_j>0$ is a constant noise amplitude. Langevin--Kramers descriptions of biological motion and related macroscopic limits are discussed, for example, in \cite{HadelerHillenLutscher2004,DolakSchmeiser2005}. If $G_j$ is a given bounded field, Lipschitz continuous in $x$, and the tips start from i.i.d.\ initial data, then the tips are i.i.d.\ processes, and It\^o's formula shows that the law $u_j=u_j(t,x,v)$ of a single tip solves the Vlasov--Fokker--Planck equation
\begin{equation}
\label{eq:kinetic_full}
    \partial_tu_j+v\cdot\nabla_xu_j+\nabla_v\cdot\bigl[(\chi_jG_j-\beta_jv)u_j\bigr]=\frac{\sigma_j^2}{2}\Delta_vu_j ;
\end{equation}
by the law of large numbers, the empirical measure of the tips converges to $u_j$ as the number of tips tends to infinity. Integrating \eqref{eq:kinetic_full} against $1$ and $v$ yields the mass and momentum balances in \eqref{eq:fluid_tips}, with $\nabla(K_j\rho_j)$ replaced by $\nabla\cdot\mathbb P_j$, where $\mathbb P_j=\int_{\mathbb R^d}(v-U_j)\otimes(v-U_j)\,u_j\,\dd v$ is the kinetic pressure tensor. The closure $\mathbb P_j=\rho_jK_j\mathbb I$ with $K_j=\sigma_j^2/(2\beta_j)$ corresponds to an isotropic Ornstein--Uhlenbeck velocity distribution. Since the right-hand side of \eqref{eq:kinetic_full} relaxes the velocity distribution toward this equilibrium at rate $\beta_j$, the closure is formally consistent at leading order in the strong-friction regime considered below. The feedback of the tips on their guidance fields through $\nu$ and $\cECM$, as well as the creation and removal of tips, are not described by \eqref{eq:SDE_tips}; they are included at the macroscopic level.
\end{remark}

In the biological setting considered here, frictional relaxation occurs on a much shorter time scale than morphogenetic development. We introduce the small dimensionless parameter $\delta_j:=1/(\beta_j\tau_{\mathrm m})$, i.e.\ the ratio between the friction relaxation time $1/\beta_j$ and the morphogenetic time scale $\tau_{\mathrm m}$, divide the momentum equation in \eqref{eq:fluid_tips} by $\beta_j$, and measure time in units of $\tau_{\mathrm m}$, lengths in units of a characteristic length $L$, and velocities in units of $L/\tau_{\mathrm m}$. Keeping the same symbols for the rescaled quantities, we obtain
\begin{equation}
\label{eq:momentum_scaled}
    \delta_j\Bigl[\partial_t(\rho_jU_j)+\nabla\cdot(\rho_jU_j\otimes U_j)\Bigr]
    =-\frac{K_j}{\beta_j}\nabla\rho_j+\frac{\chi_j}{\beta_j}\rho_jG_j-\rho_jU_j .
\end{equation}
Formally letting $\delta_j\to0$ and returning to dimensional variables gives $\rho_jU_j=-\frac{K_j}{\beta_j}\nabla\rho_j+\frac{\chi_j}{\beta_j}\rho_jG_j$, and substitution into the mass equation yields
\begin{equation}
\label{eq:keller_segel_j}
    \partial_t\rho_j=\nabla\cdot\bigl(D_{\rho_j}\nabla\rho_j-\chi_{\rho,j}\rho_jG_j\bigr),
    \qquad
    D_{\rho_j}=\frac{K_j}{\beta_j}=\frac{\sigma_j^2}{2\beta_j^2},
    \qquad
    \chi_{\rho,j}=\frac{\chi_j}{\beta_j}.
\end{equation}
In the limit, the velocity is no longer an independent unknown. For related hydrodynamic systems with friction, this limit has been justified rigorously, see e.g.~\cite{MarcatiNatalini1995,LattanzioTzavaras2017}; for the coupled system considered here, the derivation remains formal.

\subsection{Structural tissue dynamics and mean-field limit}
\label{subsec:tissue}

The cells forming the deposited tissue of network $j$ are modeled as an interacting particle system. For $A_j$ structural particles, we write
\begin{equation}
\label{eq:SDE_tissue}
    \dd X_j^{a,t}
    =
    -\frac{1}{A_j}
    \sum_{\substack{a'=1\\a'\neq a}}^{A_j}
    \nabla V_j\!\left(X_j^{a,t}-X_j^{a',t}\right)\dd t
    +\zeta_j\,\dd W_j^{a,t},
    \qquad a=1,\dots,A_j ,
\end{equation}
where the interaction potential $V_j$ describes nonlocal interactions within the deposited network, and the independent Brownian motions $W_j^{a}$ with amplitude $\zeta_j>0$ account for random structural motility. The factor $1/A_j$ is the standard mean-field scaling. It\^o's formula applied to the empirical measure $\pi^{A_j}_t:=\frac1{A_j}\sum_{a=1}^{A_j}\delta_{X^{a,t}_j}$ shows that its fluctuations are of order $A_j^{-1/2}$, and for bounded and Lipschitz continuous $\nabla V_j$, the convergence of $\pi^{A_j}$ to a deterministic limit is a classical propagation-of-chaos result \cite{sznitman1991topics}; systems of this type are studied, for instance, in \cite{morale2005interacting}. With the convention
\begin{equation}
\label{eq:convolution_definition}
    (V_j*n_j)(t,x)=\int_\Omega V_j(x-y)n_j(t,y)\,\dd y
\end{equation}
on the bounded domain $\Omega$, the limit density formally satisfies
\begin{equation}
\label{eq:tissue_macroscopic}
    \partial_tn_j=\nabla\cdot\bigl(D_{n_j}\nabla n_j+n_j\nabla(V_j*n_j)\bigr),
    \qquad
    D_{n_j}=\frac{\zeta_j^2}{2}.
\end{equation}
At the particle level, the empirical measure is normalized to have unit mass.
In the pancreatic model, however, $n_d$, $n_n$, and $n_v$ are dimensionless occupied structural fractions; we assume that the appropriate effective occupied volume and nondimensionalization have been applied before introducing the volume-filling relation.

\subsection{Specification of the pancreatic morphogenesis model}
\label{subsec:specification}

We now adapt \eqref{eq:keller_segel_j} and \eqref{eq:tissue_macroscopic} to pancreatic morphogenesis. The vascular network $n_v=n_v(x)$ has developed earlier and is a prescribed, time-independent scaffold, while the ductal and neural networks evolve dynamically, with tip densities $\rho_d$, $\rho_n$ and deposited structural fractions $n_d$, $n_n$; compare Table~\ref{tab:variables}. We first state the complete model and then explain its terms.

\subsubsection*{Complete H1 system}

The pancreatic morphogenesis model under Hypothesis H1 is
\begin{equation}
\label{eq:H1_system}
\left\{
\begin{aligned}
\partial_t\rho_d
={}&
\nabla\cdot\left(
D_{\rho_d}\nabla\rho_d
\right)
+\kappa_{d,b}g_1(\cECM)\rho_dn_d
-\mu_dg(\cECM)\rho_d,
\\[1mm]
\partial_tn_d
={}&
\nabla\cdot\left[
D_{n_d}\nabla n_d
+n_d\nabla(V_d*n_d)
+n_d\nabla p(\phi)
\right]
+\kappa_{d,g}\rho_d\cECM,
\\[1mm]
\partial_t\rho_n
={}&
\nabla\cdot\left(
D_{\rho_n}\nabla\rho_n
-\chi_{\mathrm{H1}}\rho_n\cECM\nabla\nu
\right)
-\kappa_{n,m}\rho_nn_n
+\kappa_{n,b}\rho_n\cECM,
\\[1mm]
\partial_tn_n
={}&
\nabla\cdot\left[
D_{n_n}\nabla n_n
+n_n\nabla(V_n*n_n)
+n_n\nabla p(\phi)
\right]
+\kappa_{n,g}\rho_n\cECM,
\\[1mm]
\partial_t\nu
={}&
D_\nu\Delta\nu
+c_{\nu,g}g(\cECM)n_d
-\lambda_\nu\nu,
\\[1mm]
\phi
={}&
n_d+n_n+n_v(x),
\qquad
\cECM
=
1-\phi,
\qquad
p(\phi)
=
\alpha_p\frac{\phi}{1-\phi}.
\end{aligned}
\right.
\end{equation}
Under hypothesis H2, the third equation in \eqref{eq:H1_system} is replaced by
\begin{equation}
\label{eq:neural_tip_H2}
\partial_t\rho_n
=
\nabla\cdot\left(
    D_{\rho_n}\nabla\rho_n
    -\chi_{\mathrm{H2}}\rho_n\nabla\gamma
\right)
-\kappa_{n,m}\rho_nn_n
+\kappa_{n,b}\rho_n\cECM.
\end{equation}
The diffusion, taxis, and nonlocal interaction terms are the transport terms derived in Sections~\ref{subsec:tips} and~\ref{subsec:tissue}, complemented by the crowding pressure $p(\phi)$; all remaining terms are reaction terms. Since $n_j\nabla p(\phi)=n_jp'(\phi)(\nabla n_d+\nabla n_n+\nabla n_v)$, the flux of each structural network depends on the gradients of both structural fractions. 
Moreover, under H1 the neural tip flux depends on the gradient of the signal $\nu$ and, through the factor $\cECM$, on the structural fractions, leading to a cross-diffusion system.

\subsubsection*{Volume filling and crowding pressure}

The vascular, ductal, and neural networks compete for the available physical space. The total occupied fraction $\phi=n_d+n_n+n_v$ and the free fraction $\cECM=1-\phi$, filled with extracellular matrix, satisfy the volume-filling relation
\begin{equation}
\label{eq:volume_filling}
    n_d+n_n+n_v+\cECM=1.
\end{equation}
The tip densities are not included in this relation: they represent sparse motile populations whose occupied volume is negligible compared with that of the deposited networks. Likewise, the signal $\nu$ does not occupy space. The factor $\cECM$ in the deposition terms reduces network growth as the available space is depleted, but it does not prevent transport from accumulating structural tissue near the packing limit. We therefore introduce the singular crowding pressure
\begin{equation}
\label{eq:crowding_pressure}
    p(\phi)
    =
    \alpha_p\frac{\phi}{1-\phi},
    \qquad
    \alpha_p>0,
    \qquad
    0\le\phi<1,
\end{equation}
which is increasing, $p'(\phi)=\alpha_p/(1-\phi)^2>0$, and satisfies $p(\phi)\to+\infty$ as $\phi\to1^-$. It induces the structural flux $-n_j\nabla p(\phi)$, so that the mechanical resistance becomes arbitrarily strong as the occupied fraction approaches the packing limit.
\subsubsection*{Spatial regulation and guidance fields}

To distinguish the dense central region from the expansive periphery, we introduce a regulatory function $g:[0,1]\to[0,1]$, which represents a transition around a critical ECM level $\cECM^*$. In the analysis, $g$ is Lipschitz continuous and non-increasing, see (A3), so that $g$ is large in densely occupied regions and small in the periphery, while $g_1:=1-g$ is large where free space is abundant.

The ductal tips are not guided, so that their transport is purely diffusive. For the neural tips, the guidance field in \eqref{eq:fluid_tips} is $G_n^{\mathrm{H1}}=\cECM\nabla\nu$ or $G_n^{\mathrm{H2}}=\nabla\gamma$. Under H1, the factor $\cECM$ modulates the strength of the guidance, without requiring $\cECM\nabla\nu$ to be the gradient of a potential. The corresponding effective sensitivities \eqref{eq:keller_segel_j} are denoted by $\chi_{\mathrm{H1}}$ and $\chi_{\mathrm{H2}}$.
\subsubsection*{Reaction terms}

The transport equations \eqref{eq:keller_segel_j} and \eqref{eq:tissue_macroscopic} are completed by reaction terms describing the creation, removal, and transformation of tips and tissue. These terms are introduced heuristically at the level of the diffusion model and not obtained from the derivation above.

Adding them after the strong-friction limit is consistent with the separation of time scales on which the limit is based. Branching, anastomosis, tip exhaustion, and deposition take place on the morphogenetic time scale $\tau_{\mathrm m}$, so that their rates $\kappa$ satisfy $\kappa/\beta_j=O(\delta_j)$. If a source $R$ were included in the mass balance of \eqref{eq:fluid_tips}, the associated momentum exchange (for instance $RU_j$, if newly created tips adopt the local mean velocity) would enter the rescaled momentum balance \eqref{eq:momentum_scaled} at order $\delta_j$ and would vanish in the limit. Hence, at leading order, the reactions only modify the mass balances, and the transport terms derived above remain unchanged.

The reaction terms follow standard modeling principles: Processes that require the encounter of two populations, such as the fusion of a tip with existing tissue, are described by mass-action terms proportional to the product of the corresponding densities. Processes intrinsic to a single population, such as tip exhaustion or signal decay, follow first-order kinetics. Processes that require physical space, such as the deposition of new tissue, are proportional to the free fraction $\cECM$, so that they stop when the available space is exhausted. On the time scale considered, deposited tissue is assumed to be persistent, so no degradation terms appear in the structural equations.

\subsubsection*{Ductal network}

The ductal network grows through a snail-trail mechanism \cite{scianna_review_2013}: ductal tips move randomly and deposit new structural segments at the rate $\kappa_{d,g}\rho_d\cECM$.
Branching is favored in the periphery, where free space is abundant, and is represented by $\kappa_{d,b}g_1(\cECM)\rho_d n_d$. The factor $\rho_dn_d$ expresses that new tips arise where active tips and ductal network are both present.
In contrast to the neural tips, there is no evidence that ductal tips reconnect with the already deposited ductal network, so no anastomosis term appears; tips are lost only by exhaustion in densely occupied regions at the rate $\mu_dg(\cECM)\rho_d$.
Together with the nonlocal interactions within the ductal network and the crowding pressure, these terms give the first two equations of \eqref{eq:H1_system}.
\subsubsection*{Neural network}

The neural network is described by the same tip-driven deposition mechanism. In contrast to the ductal tips, the neural tips are guided, but the biological cue responsible for this guidance is uncertain, and we consider two alternative hypotheses.
Under H1, see \eqref{eq:h1h2}, neural tips respond to the endocrine-associated signal $\nu$, which is produced by the central ductal network, with the guidance flux $\chi_{\mathrm{H1}}\rho_n\cECM\nabla\nu$; the factor $\cECM$ reduces the guidance in densely occupied regions.
Under H2, they respond to a given, time-independent guidance potential $\gamma=\gamma(x)$, provided by the vascular network that is established at the starting point of the model, with the flux $\chi_{\mathrm{H2}}\rho_n\nabla\gamma$, which does not depend on the free space. We do not impose identity between $\gamma$ and $n_v$; for the existence result, we assume $\gamma\in W^{1,\infty}(\Omega)$. The neural network forms by invasion of neural crest cells. New neural tips arise in proportion to the existing tips and to the free space available for invasion, $\kappa_{n,b}\rho_n\cECM$, and tips are lost by anastomosis with existing neural tissue at the mass-action rate $\kappa_{n,m}\rho_nn_n$. Deposition follows the same snail-trail mechanism as for the ductal network, with source term $\kappa_{n,g}\rho_n\cECM$. These terms give the third and fourth equations of \eqref{eq:H1_system} under H1, and \eqref{eq:neural_tip_H2} under H2.

\subsubsection*{Endocrine-associated signal}

The field $\nu$ represents an effective endocrine-associated signal.
Under H1, it guides the neural tips. Under H2, it does not act on the tips, so that the network dynamics do not depend on $\nu$. At this developmental stage, endocrine cells derive from and mostly reside in the ducts, preferentially in the central region of the organ \cite{jackson_real_2023}. We therefore assume that the signal is produced by the ductal network at the rate $c_{\nu,g}g(\cECM)n_d$, where the factor $g(\cECM)$ favors the production in densely occupied central regions, and that it decays at the rate $\lambda_\nu$. This gives the fifth equation of \eqref{eq:H1_system}.

\subsection{Initial and boundary conditions}

The system is supplemented with nonnegative initial data $\rho_j(0)=\rho_j^0$, $n_j(0)=n_j^0$, $\nu(0)=\nu^0$, $j\in\mathcal J$, which satisfy the admissibility condition
\begin{equation}
\label{eq:initial_volume_constraint}
    0\le\phi^0=n_d^0+n_n^0+n_v<1,
\end{equation}
and with the no-flux boundary conditions
\begin{equation}
\label{eq:bc}
\begin{gathered}
    \bigl(D_{\rho_j}\nabla\rho_j-\rho_jb_j\bigr)\cdot\mathbf n=0,
    \qquad
    \nabla\nu\cdot\mathbf n=0,
    \\
    \bigl(D_{n_j}\nabla n_j+n_j\nabla(V_j*n_j)+n_j\nabla p(\phi)\bigr)\cdot\mathbf n=0
    \qquad\text{on }\partial\Omega\times(0,T),\quad j\in\mathcal J,
\end{gathered}
\end{equation}
where $b_n$ is given by H1 or H2. Microscopic boundary interactions are not modeled; the closed domain is imposed at the continuum level. 
Additional assumptions on the initial data required for the existence theory are stated in Assumption (A4).

\section{Mathematical analysis}
\label{sec:mathematical-analysis}

\subsection{Entropy structure of the structural subsystem}
\label{subsec:entropy-structure}
 
We first analyze the entropy structure associated with the structural
variables $n_d$ and $n_n$. This analysis is independent of the
approximation procedure and provides the main a priori
estimates required for the global existence proof. We follow the general
boundedness-by-entropy strategy of \cite{Jungel2015}, adapted here to the
spatial dependence through $n_v(x)$ and to the singular pressure
$p(\phi)$.
 
Throughout this subsection, we set
\[
\phi:=n_d+n_n+n_v,
\qquad
\cECM:=1-\phi,
\qquad
\mathcal J:=\{d,n\},
\]
and recall that $p(\phi)=\alpha_p\phi/(1-\phi)$ and $p'(\phi)=\alpha_p/(1-\phi)^2>0$.
 
The singular pressure naturally induces the pressure contribution
\begin{equation*}
\label{eq:pressure_entropy}
H(\phi)
:=
\int_0^\phi p(s)\,\dd s
=
\alpha_p\bigl[-\log(1-\phi)-\phi\bigr],
\qquad
0\le\phi<1.
\end{equation*}
It satisfies $H'(\phi)=p(\phi)$ and $H''(\phi)=p'(\phi)>0$. Moreover, $H(0)=0$, $H(\phi)\ge0$, and $H(\phi)\to+\infty$ as $\phi\to1^-$. For later use, we extend $H$ by setting $H(\phi)=+\infty$ for $\phi\ge1$.
 
For the individual structural fractions, we introduce the logarithmic
entropy density $\eta(s):=s(\log s-1)+1$, $s>0$, with the continuous extension $\eta(0):=1$. The corresponding entropy functional is
\begin{equation*}
\label{eq:entropy_functional}
\mathcal H[n_d,n_n]
:=
\int_\Omega
\left[
D_{n_d}\eta(n_d)
+
D_{n_n}\eta(n_n)
+
H(\phi)
\right]\dd x.
\end{equation*}
 
To identify the associated entropy variables, we consider the entropy
density pointwise in space. For fixed $x\in\Omega$, define the admissible
set
\begin{equation*}
\label{eq:physical_state_space}
\mathcal D(x)
:=
\left\{
(n_d,n_n)\in(0,\infty)^2:
n_d+n_n+n_v(x)<1
\right\}.
\end{equation*}
The space-dependency of $\mathcal{D}(x)$ results from the space-dependency of the prescribed, time-independent vascular network $n_v(x)$. The uniform bound $0 \leq n_v \leq 1- \eta_v$ assures that the set $\mathcal{D}(x)$ is nonempty.
On $\mathcal D(x)$, we define
\begin{equation}
\label{eq:local_entropy_density}
h(x,n_d,n_n)
:=
D_{n_d}\eta(n_d)
+
D_{n_n}\eta(n_n)
+
H\bigl(n_d+n_n+n_v(x)\bigr).
\end{equation}
Thus, $\mathcal H[n_d,n_n]=\int_\Omega h(x,n_d,n_n)\,\dd x$.
 
The entropy variables are obtained by differentiating $h$ with respect to the structural variables.
This construction is possible for space-dependent $\mathcal{D}(x)$ because the inverse entropy map is defined pointwise in $x$, and differentiation in space leads to additional terms proportional to $\nabla n_v$. This gradient is controlled by $n_v \in W^{1, \infty}( \Omega)$, together with the case distinction in Lemma~\ref{lem:physical_gradients}, and therefore the entropy-variable construction is not affected by the space-dependency of $\mathcal{D}(x)$.

We write $u=(n_d,n_n)^\top$ and use the continuous representative of $n_v$.

\begin{lemma}[Entropy variables and inverse map]
\label{lem:entropy_variables}
For every fixed $x\in\Omega$, the function $h(x,\cdot)$ is strictly
convex on $\mathcal D(x)$. Its entropy variables are
\begin{equation}
\label{eq:entropy_variables}
w_d
=
D_{n_d}\log n_d+p(\phi),
\qquad
w_n
=
D_{n_n}\log n_n+p(\phi).
\end{equation}
Moreover, $D_u h(x,\cdot):\mathcal D(x)\to\mathbb R^2$ is bijective.
\end{lemma}
 
\begin{proof}
A direct computation gives
\[
D_u^2h(x,u)
=
\begin{pmatrix}
\dfrac{D_{n_d}}{n_d}+p'(\phi) & p'(\phi)\\[2mm]
p'(\phi) & \dfrac{D_{n_n}}{n_n}+p'(\phi)
\end{pmatrix}.
\]
Hence, for $z=(z_d,z_n)^\top\in\mathbb R^2$,
\[
z^\top D_u^2h(x,u)z
=
\frac{D_{n_d}}{n_d}z_d^2
+
\frac{D_{n_n}}{n_n}z_n^2
+
p'(\phi)(z_d+z_n)^2
>0
\]
for every $z\neq0$. Thus $h(x,\cdot)$ is strictly convex on
$\mathcal D(x)$, and $D_uh(x,\cdot)$ is injective.
 
To prove surjectivity, let $w=(w_d,w_n)^\top\in\mathbb R^2$. The relation
$D_uh(x,u)=w$ is equivalent to
\begin{equation}
\label{eq:nj_exp}
n_j
=
\exp\left(
\frac{w_j-p(\phi)}{D_{n_j}}
\right),
\qquad j\in\mathcal J.
\end{equation}
Therefore $\phi$ satisfies
\[
F_{x,w}(\phi)
:=
n_v(x)
+
\sum_{j\in\mathcal J}
\exp\left(
\frac{w_j-p(\phi)}{D_{n_j}}
\right)
-\phi
=0.
\]
Since $F_{x,w}(n_v(x))>0$, $\lim_{\phi\to1^-}F_{x,w}(\phi)=n_v(x)-1\le -\eta_v<0$, and
\[
F_{x,w}'(\phi)
=
-p'(\phi)
\sum_{j\in\mathcal J}
\frac{1}{D_{n_j}}
\exp\left(
\frac{w_j-p(\phi)}{D_{n_j}}
\right)
-1
\le -1,
\]
there exists a unique $\phi\in(n_v(x),1)$ such that
$F_{x,w}(\phi)=0$. Equation \eqref{eq:nj_exp} then defines a unique
$u=(n_d,n_n)^\top\in\mathcal D(x)$ satisfying $D_uh(x,u)=w$.
\end{proof}
 
We denote the inverse entropy map by $U(x,w):=\bigl(D_uh(x,\cdot)\bigr)^{-1}(w)$.

\begin{corollary}[Regularity of the inverse entropy map]
\label{cor:inverse_entropy_map}
Let $m>d/2$ be an integer and let $w\in H^m(\Omega)^2$. Then $U(\cdot,w(\cdot))\in H^1(\Omega)^2$. If $(n_d,n_n)=U(\cdot,w(\cdot))$ and $\phi=n_d+n_n+n_v$, then $p(\phi)\in H^1(\Omega)$ and, for every $j\in\mathcal J$,
\begin{equation}
\label{eq:entropy_physical_flux}
n_j\nabla w_j
=
D_{n_j}\nabla n_j
+
n_j\nabla p(\phi)
\qquad\text{a.e. in }\Omega.
\end{equation}
\end{corollary}
 
\begin{proof}
Set $R:=\|w\|_{L^\infty(\Omega)}$. From the scalar equation defining
$\phi$, together with $n_v\le1-\eta_v$ and
$p(\phi)\to+\infty$ as $\phi\to1^-$, there exists $\delta_R>0$ such that $\phi\le1-\delta_R$ a.e.\ in $\Omega$. Moreover, the computation in the proof of
Lemma~\ref{lem:entropy_variables} gives $F_{x,w}'(\phi)\le-1$.
To make the spatial dependence explicit, write the scalar equation for
$\phi$ as
\[
\mathcal F(n_v(x),w(x),\phi(x))=0,
\qquad
\mathcal F(a,w,\phi)
:=
a+\sum_{j\in\mathcal J}
\exp\left(\frac{w_j-p(\phi)}{D_{n_j}}\right)-\phi .
\]
On bounded admissible sets,
\[
\partial_\phi\mathcal F
=
-1-p'(\phi)
\sum_{j\in\mathcal J}
\frac{1}{D_{n_j}}
\exp\left(\frac{w_j-p(\phi)}{D_{n_j}}\right)
\le -1.
\]
Hence the implicit-function theorem yields
$\phi=\Phi(n_v,w)$, where $\Phi$ and the corresponding $n_j$
have bounded first derivatives on bounded admissible sets. Since $n_v\in W^{1,\infty}(\Omega)$ and $w\in H^m(\Omega)^2\hookrightarrow L^\infty(\Omega)^2$, the Sobolev chain rule gives $U(\cdot,w(\cdot))\in H^1(\Omega)^2$ and $p(\phi)\in H^1(\Omega)$. Finally, differentiating \eqref{eq:nj_exp} gives $\nabla n_j=\frac{n_j}{D_{n_j}}\bigl(\nabla w_j-\nabla p(\phi)\bigr)$, which is equivalent to \eqref{eq:entropy_physical_flux}.
\end{proof}

 We next record the diffusion matrix of the structural subsystem in the original variables. Let $u=(n_d,n_n)^\top$, $M(u)=\operatorname{diag}(n_d,n_n)$, and
\[
A(x,u)
:=
M(u)D_u^2h(x,u)
=
\begin{pmatrix}
D_{n_d}+n_dp'(\phi) & n_dp'(\phi)\\
n_np'(\phi) & D_{n_n}+n_np'(\phi)
\end{pmatrix}.
\]
Lemma~\ref{lem:entropy_coercivity} shows that the structural subsystem has the entropy structure of the boundedness-by-entropy method \cite{Jungel2015}; for constant $n_v$, it directly yields the gradient bounds of that method (see Remark~\ref{rem:constant_nv}). For spatially variable $n_v$, the existence proof instead combines the weighted dissipation $\sum_{j\in\mathcal J}\int_\Omega n_j|\nabla w_j|^2\,\dd x$ with Lemma~\ref{lem:physical_gradients}.
 
\begin{lemma}[Entropy coercivity]
\label{lem:entropy_coercivity}
Let $D_*:=\min\{D_{n_d},D_{n_n}\}$. Then $D_u^2h(x,u)A(x,u)$ is symmetric and positive definite and, for
every $z=(z_d,z_n)^\top\in\mathbb R^2$,
\begin{equation}
\label{eq:entropy_coercivity}
z^\top D_u^2h(x,u)A(x,u)z
\ge
D_*^2
\left(
\frac{z_d^2}{n_d}
+
\frac{z_n^2}{n_n}
\right).
\end{equation}
\end{lemma}
 
\begin{proof}
Set
\[
B
:=
M(u)^{1/2}D_u^2h(x,u)M(u)^{1/2}
=
\begin{pmatrix}
D_{n_d} & 0\\
0 & D_{n_n}
\end{pmatrix}
+
p'(\phi)
\begin{pmatrix}
\sqrt{n_d}\\
\sqrt{n_n}
\end{pmatrix}
\begin{pmatrix}
\sqrt{n_d} & \sqrt{n_n}
\end{pmatrix}
\ge D_*I .
\]
Thus $B^2\ge D_*^2I$. Since $D_u^2h\,A=D_u^2h\,M\,D_u^2h=M^{-1/2}B^2M^{-1/2}$, we obtain $z^\top D_u^2h\,A\,z\ge D_*^2 z^\top M^{-1}z$, which is \eqref{eq:entropy_coercivity}.
\end{proof}

 
We now derive the entropy inequality for the structural subsystem.
Using \eqref{eq:entropy_physical_flux}, the $n_d$- and $n_n$-equations
in \eqref{eq:H1_system} can be written as
\begin{equation}
\label{eq:structural_entropy_form}
\partial_t n_j
=
\nabla\cdot\left(
n_j\nabla w_j
+
n_j\nabla(V_j*n_j)
\right)
+
\kappa_{j,g}\rho_j\cECM,
\qquad j\in\mathcal J.
\end{equation}
 
\begin{lemma}[Entropy inequality]
\label{lem:entropy_inequality}
Let $(\rho_d,n_d,\rho_n,n_n,\nu)$ be a sufficiently regular solution
of the H1 system and assume that $(n_d(t,x),n_n(t,x))\in\mathcal D(x)$ for a.e.\ $(t,x)\in Q_T$. Then
\begin{equation}
\label{eq:entropy_inequality}
\frac{\dd}{\dd t}\mathcal H[n_d,n_n]
+
\frac12
\sum_{j\in\mathcal J}
\int_\Omega n_j|\nabla w_j|^2\,\dd x
\le
C
+
\alpha_p
\sum_{j\in\mathcal J}
\kappa_{j,g}\|\rho_j\|_{L^1(\Omega)},
\end{equation}
where $C>0$ depends only on the structural parameters, the interaction
kernels, and $\Omega$.
\end{lemma}
 
\begin{proof}
Since $n_v$ is independent of time, $\partial_t\phi=\partial_tn_d+\partial_tn_n$, and therefore $\frac{\dd}{\dd t}\mathcal H[n_d,n_n]=\sum_{j\in\mathcal J}\int_\Omega w_j\,\partial_tn_j\,\dd x$.
Testing \eqref{eq:structural_entropy_form} by $w_j$ and using the
no-flux boundary conditions yields
\begin{align*}
\frac{\dd}{\dd t}\mathcal H[n_d,n_n]
={}&
-\sum_{j\in\mathcal J}
\int_\Omega n_j|\nabla w_j|^2\,\dd x
\\
&-
\sum_{j\in\mathcal J}
\int_\Omega
n_j\nabla(V_j*n_j)\cdot\nabla w_j\,\dd x
+
\sum_{j\in\mathcal J}
\kappa_{j,g}
\int_\Omega\rho_j\cECM w_j\,\dd x .
\end{align*}
Since $0<n_j<1$ and $V_j\in W^{1,\infty}(\Omega-\Omega)$,
\[
\|\nabla(V_j*n_j)\|_{L^\infty(\Omega)}
\le
\|\nabla V_j\|_{L^\infty(\Omega-\Omega)}
\|n_j\|_{L^1(\Omega)}
\le C.
\]
Hence Young's inequality gives
\[
\left|
\int_\Omega
n_j\nabla(V_j*n_j)\cdot\nabla w_j\,\dd x
\right|
\le
\frac14
\int_\Omega n_j|\nabla w_j|^2\,\dd x
+
C.
\]
For the source term, \eqref{eq:entropy_variables} yields $\cECM w_j=D_{n_j}\cECM\log n_j+\cECM p(\phi)$. Since $0<n_j<1$, $D_{n_j}\cECM\log n_j\le0$, while
\[
\cECM p(\phi)
=
(1-\phi)\alpha_p\frac{\phi}{1-\phi}
=
\alpha_p\phi
\le\alpha_p.
\]
Thus $\cECM w_j\le\alpha_p$, and, since $\rho_j\ge0$, $\kappa_{j,g}\int_\Omega\rho_j\cECM w_j\,\dd x\le\alpha_p\kappa_{j,g}\|\rho_j\|_{L^1(\Omega)}$. Combining the preceding estimates proves
\eqref{eq:entropy_inequality}.
\end{proof}

 
\begin{lemma}[Control of the physical gradients]
\label{lem:physical_gradients}
Let $(n_d,n_n)$ be sufficiently regular and satisfy $(n_d(t,x),n_n(t,x))\in\mathcal D(x)$ for a.e.\ $(t,x)\in Q_T$. Then, for a.e. $t\in(0,T)$,
\begin{equation}
\label{eq:Lem8}
\|\nabla p(\phi)(t)\|_{L^2(\Omega)}^2
+
\sum_{j\in\mathcal J}
\|\nabla n_j(t)\|_{L^2(\Omega)}^2
\le
C
\left(
1+
\sum_{j\in\mathcal J}
\int_\Omega
n_j|\nabla w_j|^2\,\dd x
\right),
\end{equation}
where $C>0$ depends only on the structural parameters,
$\eta_v$, $\Omega$, and
$\|\nabla n_v\|_{L^2(\Omega)}$.
\end{lemma}
 
\begin{proof}
From \eqref{eq:entropy_variables}, $\nabla n_j=\frac{n_j}{D_{n_j}}\bigl(\nabla w_j-\nabla p(\phi)\bigr)$, $j\in\mathcal J$. Since $\nabla p(\phi)=p'(\phi)\bigl(\nabla n_d+\nabla n_n+\nabla n_v\bigr)$, we obtain
\[
\left[
1+
p'(\phi)
\left(
\frac{n_d}{D_{n_d}}
+
\frac{n_n}{D_{n_n}}
\right)
\right]
\nabla p(\phi)
=
p'(\phi)
\left(
\frac{n_d}{D_{n_d}}\nabla w_d
+
\frac{n_n}{D_{n_n}}\nabla w_n
+
\nabla n_v
\right).
\]
Let $D_{\max}:=\max\{D_{n_d},D_{n_n}\}$. If $n_d+n_n\ge\eta_v/2$, then $n_d/D_{n_d}+n_n/D_{n_n}\ge\eta_v/(2D_{\max})$. If instead $n_d+n_n<\eta_v/2$, then $n_v\le1-\eta_v$ gives $\cECM=1-n_v-n_d-n_n\ge\eta_v/2$, and therefore $p'(\phi)=\alpha_p/\cECM^2\le4\alpha_p/\eta_v^2$. Consequently,
\[
\frac{p'(\phi)}
{
1+
p'(\phi)
\left(
\dfrac{n_d}{D_{n_d}}
+
\dfrac{n_n}{D_{n_n}}
\right)
}
\le C.
\]
Since $0<n_j<1$, it follows that
\[
|\nabla p(\phi)|
\le
C
\left(
\sqrt{n_d}\,|\nabla w_d|
+
\sqrt{n_n}\,|\nabla w_n|
+
|\nabla n_v|
\right).
\]
Hence
\[
\|\nabla p(\phi)\|_{L^2(\Omega)}^2
\le
C
\left(
\sum_{j\in\mathcal J}
\int_\Omega
n_j|\nabla w_j|^2\,\dd x
+
\|\nabla n_v\|_{L^2(\Omega)}^2
\right).
\]
Finally, $|\nabla n_j|\le D_{n_j}^{-1}\bigl(\sqrt{n_j}\,|\nabla w_j|+|\nabla p(\phi)|\bigr)$, which proves \eqref{eq:Lem8}.
\end{proof}

\begin{remark}\label{rem:constant_nv}
If $n_v$ were constant, Lemma~\ref{lem:entropy_coercivity} would directly give bounds for $\nabla\sqrt{n_j}$, as in \cite{Jungel2015}. Since $n_v$ depends on $x$, $\nabla w_j$ contains the additional term $p'(\phi)\nabla n_v$, which is singular as $\phi\to1$; this term is controlled in Lemma~\ref{lem:physical_gradients}.
\end{remark}

 
\begin{lemma}[Control of the pressure mean]
\label{lem:pressure_mean}
Assume that $n_d,n_n\ge0$ and $0\le\phi<1$ a.e.\ in $Q_T$, and that
\[
n_d,n_n\in L^2(0,T;H^1(\Omega)),
\quad
\mathcal H[n_d,n_n]\in L^\infty(0,T),
\quad \text{ and } \quad
\nabla p(\phi)\in L^2(Q_T).
\]
Then $p(\phi)\in L^2(0,T;H^1(\Omega))$, and
\[
\|p(\phi)\|_{L^2(0,T;H^1(\Omega))}
\le
C\bigl(1+\|\nabla p(\phi)\|_{L^2(Q_T)}\bigr),
\]
where $C>0$ depends only on $T$, $\Omega$, $\alpha_p$, and $\|\mathcal H[n_d,n_n]\|_{L^\infty(0,T)}$.
\end{lemma}

\begin{proof}
Since $H(\phi)=\alpha_p\bigl[-\log\cECM-\phi\bigr]$, the entropy bound and $0\le\phi<1$ imply $\int_\Omega-\log\cECM(t,x)\,\dd x\le L_T$ for a.e.\ $t\in(0,T)$ and some $L_T>0$.  More precisely, since $D_{n_j}\eta(n_j)\ge0$ and $\phi<1$, one can take $L_T:=\alpha_p^{-1}\|\mathcal H[n_d,n_n]\|_{L^\infty(0,T)}+|\Omega|$. Set
\[
\delta_T
:=
\exp\left(-\frac{2L_T}{|\Omega|}\right),
\qquad
E_t
:=
\{x\in\Omega:\cECM(t,x)\ge\delta_T\}.
\]
Then $|E_t|\ge|\Omega|/2$ for a.e.\ $t\in(0,T)$. Indeed, $-\log\cECM\ge0$ in $\Omega$, since $0<\cECM\le1$, and $-\log\cECM>-\log\delta_T=2L_T/|\Omega|$ on $\Omega\setminus E_t$. Hence
\[
L_T
\ge
\int_{\Omega\setminus E_t}-\log\cECM(t,x)\,\dd x
\ge
\frac{2L_T}{|\Omega|}\,|\Omega\setminus E_t|,
\]
that is, $|\Omega\setminus E_t|\le|\Omega|/2$. Moreover, on $E_t$, $p(\phi)=\alpha_p\phi/\cECM\le\alpha_p/\delta_T$.
 
We use the following consequence of the Poincar\'e--Wirtinger
inequality: if $E\subset\Omega$ is measurable and
$|E|\ge|\Omega|/2$, then
\begin{equation}
\label{eq:anchored_poincare}
\|f\|_{L^2(\Omega)}
\le
C
\left(
\|\nabla f\|_{L^2(\Omega)}
+
\|f\|_{L^2(E)}
\right),
\qquad
f\in H^1(\Omega),
\end{equation}
where $C$ is independent of $E$. Indeed, denoting by $f_\Omega$ the
mean of $f$ over $\Omega$, the Poincar\'e--Wirtinger inequality and
$|E|\ge|\Omega|/2$ give $|f_\Omega|\le C\bigl(\|f\|_{L^2(E)}+\|\nabla f\|_{L^2(\Omega)}\bigr)$, which yields \eqref{eq:anchored_poincare}.
 
Since $n_v\in W^{1,\infty}(\Omega)$, $\phi\in L^2(0,T;H^1(\Omega))$. For $M>0$, set $p_M:=\min\{p(\phi),M\}$. Then $p_M\in L^2(0,T;H^1(\Omega))$ and $|\nabla p_M|\le|\nabla p(\phi)|$ a.e.\ in $Q_T$. Applying \eqref{eq:anchored_poincare} with $E=E_t$ yields
\[
\|p_M(t)\|_{L^2(\Omega)}
\le
C_T
\left(
1+
\|\nabla p(\phi)(t)\|_{L^2(\Omega)}
\right)
\]
for a.e. $t\in(0,T)$, with a constant independent of $M$.
Integrating in time and letting $M\to\infty$ gives $p(\phi)\in L^2(Q_T)$ with $\|p(\phi)\|_{L^2(Q_T)}\le C_T\bigl(T^{1/2}+\|\nabla p(\phi)\|_{L^2(Q_T)}\bigr)$. Together with $\nabla p(\phi)\in L^2(Q_T)$, this proves $p(\phi)\in L^2(0,T;H^1(\Omega))$ and the asserted bound. Since the argument is pointwise in time, it also shows that $\|p(\phi)\|_{L^2(\Omega)}\le C\bigl(1+\|\nabla p(\phi)\|_{L^2(\Omega)}\bigr)$ at a fixed time, with $C$ depending only on $\Omega$, $\alpha_p$, and an upper bound for $\mathcal H[n_d,n_n]$; this version is used at the time-discrete level in Section~\ref{subsec:global-existence}.
\end{proof}
 
The tip masses appearing on the right-hand side of
\eqref{eq:entropy_inequality} are controlled directly by the tip
equations. Using the no-flux boundary conditions,
$0\le g,g_1\le1$, $0\le n_j\le1$, and
$0\le\cECM\le1$, we obtain
\[
\frac{\dd}{\dd t}\|\rho_d(t)\|_{L^1(\Omega)}
\le
\kappa_{d,b}\|\rho_d(t)\|_{L^1(\Omega)},
\qquad
\frac{\dd}{\dd t}\|\rho_n(t)\|_{L^1(\Omega)}
\le
\kappa_{n,b}\|\rho_n(t)\|_{L^1(\Omega)}.
\]
Hence, by Gronwall's lemma,
\begin{equation}
\label{eq:tip_mass_estimates}
\|\rho_d(t)\|_{L^1(\Omega)}
\le
e^{\kappa_{d,b}t}\|\rho_d^0\|_{L^1(\Omega)},
\qquad
\|\rho_n(t)\|_{L^1(\Omega)}
\le
e^{\kappa_{n,b}t}\|\rho_n^0\|_{L^1(\Omega)}.
\end{equation}

 
\begin{proposition}[Structural a priori estimates]
\label{prop:structural_apriori}
Let $(\rho_d,n_d,\rho_n,n_n,\nu)$ be a sufficiently regular solution
of the H1 system on $(0,T)$ and assume that $(n_d(t,x),n_n(t,x))\in\mathcal D(x)$ for a.e.\ $(t,x)\in Q_T$. Then there exists $C_T>0$ such that
\begin{equation}
\label{eq:structural_apriori_estimate}
\|\mathcal H[n_d,n_n]\|_{L^\infty(0,T)}
+
\sum_{j\in\mathcal J}
\|n_j\|_{L^2(0,T;H^1(\Omega))}^2
+
\|p(\phi)\|_{L^2(0,T;H^1(\Omega))}^2
\le C_T.
\end{equation}
Moreover,
\begin{equation}
\label{eq:weighted_dissipation_estimate}
\sum_{j\in\mathcal J}
\int_0^T\int_\Omega
n_j|\nabla w_j|^2\,\dd x\,\dd t
\le C_T.
\end{equation}
\end{proposition}
 
\begin{proof}
Integrating \eqref{eq:entropy_inequality} in time and using
\eqref{eq:tip_mass_estimates} yields
\[
\|\mathcal H[n_d,n_n]\|_{L^\infty(0,T)}
+
\sum_{j\in\mathcal J}
\int_0^T\int_\Omega
n_j|\nabla w_j|^2\,\dd x\,\dd t
\le C_T,
\]
where we used that $\mathcal H[n_d^0,n_n^0]<\infty$ by (A4). Integrating \eqref{eq:Lem8} over time gives
\[
\sum_{j \in \mathcal{J}}
\|\nabla n_j\|_{L^2(Q_T)}^2
+
\|\nabla p(\phi)\|_{L^2(Q_T)}^2
\leq C_T.
\]
Applying Lemma~\ref{lem:pressure_mean} then yields $p(\phi)\in L^2(0,T;H^1(\Omega))$. This proves \eqref{eq:structural_apriori_estimate} and
\eqref{eq:weighted_dissipation_estimate}.
\end{proof}
\subsection{Global existence of weak solutions}
\label{subsec:global-existence}
 
We now use the entropy structure established above to construct global
weak solutions of the H1 system. The structural subsystem is treated by
a regularized time-discrete approximation in entropy variables, while the
signal and tip equations are handled by standard parabolic estimates.
 
\begin{proof}[Proof of Theorem~\ref{thm:global_existence_H1}]
Fix $T>0$ and let $\tau=T/N$, $t_k=k\tau$, $I_k=(t_{k-1},t_k]$, $k=1,\ldots,N$.
We initialize the scheme with the structural data from \textnormal{(A4)}.
For $k\ge1$, $n_j^{k-1}$ denotes the structural approximation at the
time level $t_{k-1}$. Assuming that $(n_d^{k-1},n_n^{k-1})$ has been
constructed, set $\cECM^{k-1}=1-n_d^{k-1}-n_n^{k-1}-n_v$.
 
On $I_k$, we first solve the signal equation with $n_d^{k-1}$ and $\cECM^{k-1}$ frozen and subsequently the two H1 tip equations with
$n_d^{k-1}$, $n_n^{k-1}$, and $\cECM^{k-1}$ frozen. The values at
$t_{k-1}$ are used as initial data on $I_k$. Since $0\le n_j^{k-1}\le1$ and $0\le\cECM^{k-1}\le1$, the maximum principle gives $0\le\nu^\tau\le\|\nu^0\|_{L^\infty(\Omega)}+c_{\nu,g}T$. The function $\nu^\tau$ solves on $(0,T)$ the Neumann problem $\partial_t\nu^\tau-D_\nu\Delta\nu^\tau=f^\tau$, $\nu^\tau(0)=\nu^0$, with $f^\tau:=c_{\nu,g}g(\cECM^{k-1})n_d^{k-1}-\lambda_\nu\nu^\tau$ on $I_k$; by the preceding bound, $f^\tau$ is bounded in $L^\infty(Q_T)$ uniformly in $\tau$. By \textnormal{(A4)}, $\nu^0\in W^{2,q}(\Omega)$ with $q>d+2$ lies in the trace space of $W^{2,1}_q(Q_T)$ and satisfies the compatibility condition $\nabla\nu^0\cdot\mathbf n=0$; hence maximal $L^q$-regularity \cite{DenkHieberPruss2007} shows that $\nu^\tau$ is bounded in $W^{2,1}_q(Q_T)$, and since $q>d+2$, the embedding $W^{2,1}_q(Q_T)\hookrightarrow C^{1+\alpha,(1+\alpha)/2}(\overline{Q_T})$ \cite[Chapter~II, \S3]{LSU1968}, for $0<\alpha<1-(d+2)/q$, yields, uniformly in $\tau$,
\[
\nu^\tau
\quad\text{bounded in}\quad
L^\infty(Q_T)\cap L^2(0,T;H^1(\Omega)),
\qquad
\nabla\nu^\tau
\quad\text{bounded in}\quad
L^\infty(Q_T),
\]
and, since the tip equations are then linear diffusion--reaction equations with bounded coefficients, with a bounded drift in the neural equation, energy estimates and the maximum principle give $\rho_j^\tau\ge0$ and, for $j\in\mathcal J$,
\[
\rho_j^\tau
\quad\text{bounded in}\quad
L^\infty(0,T;L^2(\Omega))
\cap L^2(0,T;H^1(\Omega)),
\]
together with
\[
\partial_t\nu^\tau,\,
\partial_t\rho_j^\tau
\quad\text{bounded in}\quad
L^2(0,T;(H^1(\Omega))').
\]
 
For $j\in\mathcal J$, define the time averages $\bar\rho_j^k:=\frac1\tau\int_{I_k}\rho_j^\tau(t)\,\dd t$. By Jensen's inequality, $\tau\sum_{k=1}^N\|\bar\rho_j^k\|_{L^2(\Omega)}^2\le\|\rho_j^\tau\|_{L^2(Q_T)}^2\le C_T$.
 
We next construct the structural iterates. Let $m=2>d/2$ be an integer
and let $\vartheta>0$. At the $k$-th time level, we seek regularized
entropy variables $w^{k,\vartheta}=(w_d^{k,\vartheta},w_n^{k,\vartheta})\in H^m(\Omega)^2$ and define the corresponding structural variables by $(n_d^{k,\vartheta},n_n^{k,\vartheta})=U(\cdot,w^{k,\vartheta})$. Set $\phi^{k,\vartheta}=n_d^{k,\vartheta}+n_n^{k,\vartheta}+n_v$ and $\cECM^{k,\vartheta}=1-\phi^{k,\vartheta}$. By construction of the inverse entropy map, $n_d^{k,\vartheta},n_n^{k,\vartheta}>0$ and $\phi^{k,\vartheta}<1$ a.e.\ in $\Omega$.
 
The regularized discrete problem reads
\begin{align}
&\frac1\tau
\sum_{j\in\mathcal J}
\int_\Omega
(n_j^{k,\vartheta}-n_j^{k-1})\psi_j\,\dd x
+
\sum_{j\in\mathcal J}
\int_\Omega
n_j^{k,\vartheta}
\nabla w_j^{k,\vartheta}\cdot\nabla\psi_j\,\dd x
\nonumber\\
&\quad+
\sum_{j\in\mathcal J}
\int_\Omega
n_j^{k,\vartheta}
\nabla(V_j*n_j^{k,\vartheta})\cdot\nabla\psi_j\,\dd x
+
\vartheta
(w^{k,\vartheta},\psi)_{H^m(\Omega)^2}
\nonumber\\
&\qquad=
\sum_{j\in\mathcal J}
\kappa_{j,g}
\int_\Omega
\bar\rho_j^k\cECM^{k,\vartheta}\psi_j\,\dd x
\label{eq:regularized_discrete_problem}
\end{align}
for every $\psi=(\psi_d,\psi_n)\in H^m(\Omega)^2$. The deposition term is evaluated at the new time level, so that the cancellation $\cECM^{k,\vartheta}p(\phi^{k,\vartheta})=\alpha_p\phi^{k,\vartheta}$ of Lemma~\ref{lem:entropy_inequality} is available when testing with $w^{k,\vartheta}$.

For fixed $\vartheta>0$, define the Leray--Schauder map on
$C(\overline\Omega)^2$ by freezing the nonlinear coefficients
$\bar n_j=U_j(\cdot,\bar w)$, $\bar c_{\mathrm{ECM}} =1-\bar n_d-\bar n_n-n_v$, $\nabla(V_j*\bar n_j)$
in \eqref{eq:regularized_discrete_problem}, and solving the resulting
coercive linear problem for $w$, in which the homotopy parameter $\sigma\in[0,1]$ multiplies all terms except the diffusion and the regularization terms. For $d/2<s<m$, $H^m(\Omega)^2\hookrightarrow\hookrightarrow H^s(\Omega)^2\hookrightarrow C(\overline\Omega)^2$, so the solution map is compact. For the Leray--Schauder homotopy,
testing the corresponding equation with $w^{k,\vartheta}$ yields an
a priori bound independent of the homotopy parameter.
By the convexity of $h$ and the estimates used in Lemma~\ref{lem:entropy_inequality},
\begin{align}
&
\mathcal H[n_d^{k,\vartheta},n_n^{k,\vartheta}]
-
\mathcal H[n_d^{k-1},n_n^{k-1}]
+
\frac{\tau}{2}
\sum_{j\in\mathcal J}
\int_\Omega
n_j^{k,\vartheta}
|\nabla w_j^{k,\vartheta}|^2\,\dd x
\nonumber\\
&\qquad
+
\tau\vartheta
\|w^{k,\vartheta}\|_{H^m(\Omega)^2}^2
\le
C\tau
+
C\tau
\sum_{j\in\mathcal J}
\|\bar\rho_j^k\|_{L^1(\Omega)} .
\label{eq:discrete_entropy_estimate}
\end{align}
Set
\[
\mathcal D^{k,\vartheta}
:=
\sum_{j\in\mathcal J}
\int_\Omega
n_j^{k,\vartheta}
|\nabla w_j^{k,\vartheta}|^2\,\dd x
\quad\text{and}\quad
\mathcal G^{k,\vartheta}
:=
\sum_{j\in\mathcal J}
\|\nabla n_j^{k,\vartheta}\|_{L^2(\Omega)}^2
+
\|\nabla p(\phi^{k,\vartheta})\|_{L^2(\Omega)}^2.
\]
The argument of Lemma~\ref{lem:physical_gradients}, applied at the
$k$-th time level, gives $\mathcal G^{k,\vartheta}\le C_0\bigl(1+\mathcal D^{k,\vartheta}\bigr)$, where $C_0$ is independent of $k$, $\tau$, and $\vartheta$. Therefore,
for some $c_0>0$,
\begin{align}
&
\mathcal H[n_d^{k,\vartheta},n_n^{k,\vartheta}]
-
\mathcal H[n_d^{k-1},n_n^{k-1}]
+
c_0\tau\mathcal G^{k,\vartheta}
+
\tau\vartheta
\|w^{k,\vartheta}\|_{H^m(\Omega)^2}^2
\nonumber\\
&\qquad\le
C\tau
+
C\tau
\sum_{j\in\mathcal J}
\|\bar\rho_j^k\|_{L^1(\Omega)} .
\label{eq:discrete_physical_estimate}
\end{align}
 
We now let $\vartheta\to0$ at the fixed time level $k$. The preceding
estimate and the pressure-mean argument of
Lemma~\ref{lem:pressure_mean} give uniform $H^1(\Omega)$-bounds for
$n_j^{k,\vartheta}$ and $p(\phi^{k,\vartheta})$. Hence, up to a
subsequence,
\[
n_j^{k,\vartheta}
\rightharpoonup n_j^k
\ \text{in }H^1(\Omega),
\qquad
n_j^{k,\vartheta}
\to n_j^k
\ \text{in }L^2(\Omega)
\ \text{and a.e. in }\Omega,
\qquad
p(\phi^{k,\vartheta})
\rightharpoonup p(\phi^k)
\ \text{in }H^1(\Omega).
\]
Indeed, the entropy bound, together with the extension $H(s)=+\infty$ for $s\ge1$, and Fatou's lemma imply $\phi^k<1$ a.e.\ in $\Omega$, which identifies the weak pressure limit.
Moreover, \eqref{eq:discrete_entropy_estimate} implies $\sqrt{\vartheta}\,\|w^{k,\vartheta}\|_{H^m(\Omega)^2}\le C$, and therefore $\vartheta(w^{k,\vartheta},\psi)_{H^m(\Omega)^2}\to0$ for every $\psi\in H^m(\Omega)^2$.
 
Using \eqref{eq:entropy_physical_flux}, $n_j^{k,\vartheta}\nabla w_j^{k,\vartheta}=D_{n_j}\nabla n_j^{k,\vartheta}+n_j^{k,\vartheta}\nabla p(\phi^{k,\vartheta})$, we pass to the limit in the structural fluxes. The nonlocal terms converge
by the strong convergence of $n_j^{k,\vartheta}$ and
$V_j\in W^{1,\infty}(\Omega-\Omega)$, while the source terms converge
by the strong convergence of $\cECM^{k,\vartheta}$. Thus, by density,
for every $\psi\in H^1(\Omega)$,
\begin{align}
&
\frac1\tau
\int_\Omega
(n_j^k-n_j^{k-1})\psi\,\dd x
+
\int_\Omega
\left[
D_{n_j}\nabla n_j^k
+
n_j^k\nabla p(\phi^k)
+
n_j^k\nabla(V_j*n_j^k)
\right]\cdot\nabla\psi\,\dd x
\nonumber\\
&\qquad=
\kappa_{j,g}
\int_\Omega
\bar\rho_j^k\cECM^k\psi\,\dd x,
\qquad
j\in\mathcal J.
\label{eq:unregularized_discrete_problem}
\end{align}
Weak lower semicontinuity in
\eqref{eq:discrete_physical_estimate} gives
\begin{align}
&
\mathcal H[n_d^k,n_n^k]
-
\mathcal H[n_d^{k-1},n_n^{k-1}]
+
c_0\tau
\left[
\sum_{j\in\mathcal J}
\|\nabla n_j^k\|_{L^2(\Omega)}^2
+
\|\nabla p(\phi^k)\|_{L^2(\Omega)}^2
\right]
\nonumber\\
&\qquad\le
C\tau
+
C\tau
\sum_{j\in\mathcal J}
\|\bar\rho_j^k\|_{L^1(\Omega)} .
\label{eq:discrete_physical_limit}
\end{align}
We first perform the limit $\vartheta\to0$ at time level $k$ and then
use $(n_d^k,n_n^k)$ to construct the $(k+1)$-st iterate.
 
Summing \eqref{eq:discrete_physical_limit} over $k$ and using the
tip-mass estimates yields
\begin{equation}
\label{eq:uniform_discrete_structural_bounds}
\max_{1\le k\le N}
\mathcal H[n_d^k,n_n^k]
+
\tau\sum_{k=1}^N
\left[
\sum_{j\in\mathcal J}
\|\nabla n_j^k\|_{L^2(\Omega)}^2
+
\|\nabla p(\phi^k)\|_{L^2(\Omega)}^2
\right]
\le C_T.
\end{equation}
The pressure-mean estimate also gives that $p(\phi^\tau)$ is bounded in $L^2(0,T;H^1(\Omega))$.
 
For $t\in I_k$, define the piecewise-constant interpolants $n_j^\tau(t):=n_j^k$ and $\underline n_j^\tau(t):=n_j^{k-1}$, and define
$\phi^\tau$, $\underline\phi^\tau$,
$\cECM^\tau$, and $\underline{\cECM}^{\,\tau}$ accordingly.
From \eqref{eq:unregularized_discrete_problem},
\begin{equation}
\label{eq:discrete_time_derivative}
\left\|
\frac{n_j^\tau-\underline n_j^\tau}{\tau}
\right\|_{L^2(0,T;(H^1(\Omega))')}
\le C_T,
\qquad
j\in\mathcal J.
\end{equation}
Combining \eqref{eq:discrete_time_derivative} with
\eqref{eq:uniform_discrete_structural_bounds} and using $H^1(\Omega)\Subset L^2(\Omega)\hookrightarrow (H^1(\Omega))'$, the discrete Aubin--Lions compactness result of Dreher and J\"ungel
\cite{DreherJungel2012} yields, up to a subsequence,
\[
n_j^\tau\to n_j,
\qquad
\underline n_j^\tau\to n_j
\quad\text{strongly in }L^2(Q_T)
\]
and almost everywhere in $Q_T$; for $\underline n_j^\tau$, which equals $n_j^0$ on $(0,\tau]$ and need not belong to $H^1(\Omega)$, we use in addition that $\int_0^\tau\|n_j^1-n_j^0\|_{L^2(\Omega)}^2\,\dd t\le|\Omega|\tau$ and, by \eqref{eq:discrete_time_derivative},
\[
\int_\tau^T\|n_j^\tau-\underline n_j^\tau\|_{L^2(\Omega)}^2\,\dd t
\le
\|n_j^\tau-\underline n_j^\tau\|_{L^2(\tau,T;H^1(\Omega))}
\|n_j^\tau-\underline n_j^\tau\|_{L^2(0,T;(H^1(\Omega))')}
\le C_T\tau.
\]
Since the structural fractions are
uniformly bounded, $\phi^\tau,\underline\phi^\tau\to\phi$ and $\cECM^\tau,\underline{\cECM}^{\,\tau}\to\cECM$ strongly in $L^r(Q_T)$ for every finite $r\ge1$ and almost everywhere in $Q_T$.
 
The parabolic estimates and the Aubin--Lions lemma give, again up to a
subsequence,
\[
\rho_j^\tau\to\rho_j,
\quad
\nu^\tau\to\nu
\quad\text{strongly in }L^2(Q_T),
\qquad
\nabla\nu^\tau
\overset{*}{\rightharpoonup}
\nabla\nu
\quad\text{in }L^\infty(Q_T).
\]
Moreover, if $\bar\rho_j^\tau(t):=\bar\rho_j^k$ for $t\in I_k$, then $\bar\rho_j^\tau\to\rho_j$ strongly in $L^2(Q_T)$. This follows from the strong convergence of $\rho_j^\tau$ and the contractivity and strong convergence of the piecewise-constant time-averaging operators in $L^2(Q_T)$.
 
By \eqref{eq:uniform_discrete_structural_bounds} and the pressure-mean
estimate, $p(\phi^\tau)\rightharpoonup\overline p$ in $L^2(0,T;H^1(\Omega))$ for some $\overline p$. Since $\phi^\tau\to\phi$ a.e.\ in $Q_T$, Fatou's lemma and the extended entropy imply $\int_{Q_T}H(\phi)\,\dd x\,\dd t<\infty$ and $\phi<1$ a.e.\ in $Q_T$. Consequently, $p(\phi^\tau)\to p(\phi)$ a.e.\ in $Q_T$, and the uniform $L^2$-bound identifies $\overline p=p(\phi)$.
 
The strong convergence of $n_j^\tau$ implies $\nabla(V_j*n_j^\tau)\to\nabla(V_j*n_j)$ strongly in $L^2(0,T;L^\infty(\Omega))$. Furthermore, the Lipschitz continuity of $g$ gives $g(\cECM^\tau)\to g(\cECM)$ and $g_1(\cECM^\tau)\to g_1(\cECM)$ strongly in every finite $L^r(Q_T)$. Together with the preceding
convergences, this permits passage to the limit in all structural,
reaction, and deposition terms.

Likewise, for the neural taxis term,
\[
\rho_n^\tau\underline{\cECM}^{\,\tau}\nabla\nu^\tau
\to
\rho_n\cECM\nabla\nu
\]
in the sense of distributions.
 
We therefore recover the weak formulation of the H1 system.
The limiting functions have the regularity stated in
Definition~\ref{def:weak-solution}; nonnegativity is preserved under
the approximation and $0\le\phi<1$ a.e.\ in $Q_T$.
The time-derivative bounds, together with the Lions--Magenes theorem
\cite{LionsMagenes1972}, yield the required temporal continuity, while
passage to the limit in the discrete formulation identifies the initial
data. Finally, weak lower semicontinuity in
\eqref{eq:uniform_discrete_structural_bounds} yields the structural bounds required in Definition \ref{def:weak-solution}.
Since $T>0$ was arbitrary, the solution exists on every finite time
interval.
\end{proof}

\subsection{Proof of Corollary~\ref{cor:H2}}
 
\begin{proof}
Only the neural tip flux is modified. Under Hypothesis H2, $b_n=\chi_{\mathrm H2}\nabla\gamma$ in \eqref{eq:h1h2}, which is bounded since $\gamma\in W^{1,\infty}(\Omega)$. Hence the same
parabolic estimates, structural entropy estimates, and compactness
arguments used in the proof of
Theorem~\ref{thm:global_existence_H1} remain valid. In particular, $\rho_n^\tau\to\rho_n$ strongly in $L^2(Q_T)$, and therefore $\chi_{\mathrm H2}\rho_n^\tau\nabla\gamma\to\chi_{\mathrm H2}\rho_n\nabla\gamma$ strongly in $L^2(Q_T)$.
All remaining terms are unchanged. Passing to the limit in the weak
formulation yields a weak solution of the H2 system with the regularity stated in Definition~\ref{def:weak-solution}.
\end{proof}
\subsection{Proof of Theorem~\ref{StabilityAnalysis}}
\label{subsec:proof-stability}
 
We study the response of a homogeneous steady state to small spatial perturbations. For the local reaction--diffusion components, the usual Neumann eigenfunction decomposition applies, \cite{Murray2003}. The structural subsystem contains nonlocal interaction operators and is treated variationally. The symmetry of $V_j$ implies that $\mathcal K_j$ is self-adjoint on $L^2(\Omega)$, while $\mathcal K_j1=\mathrm{const}$ ensures that a spatially homogeneous structural density generates no nonlocal drift.
 
\subsubsection*{Linearization.}
Consider the strictly unsaturated homogeneous steady state
\begin{equation}\label{eq:HSS}
\mathbf u_0=(0,n_{d0},0,n_{n0},\nu_0)^\top,\qquad n_{d0},n_{n0}>0,
\end{equation}
where $\phi_0:=n_{d0}+n_{n0}+n_{v0}<1$, $c_{\mathrm{ECM},0}:=1-\phi_0>0$, and $\nu_0:=c_{\nu,g}g(c_{\mathrm{ECM},0})n_{d0}/\lambda_\nu\ge0$.
By \eqref{eq:kernel-ass}, the nonlocal drifts vanish at $\mathbf u_0$, and the pressure is spatially constant. Introduce perturbations
\[
\rho_d=\varepsilon r_d,\qquad n_d=n_{d0}+\varepsilon z_d,
\qquad \rho_n=\varepsilon r_n,\qquad n_n=n_{n0}+\varepsilon z_n,
\qquad \nu=\nu_0+\varepsilon s,
\]
with $0<\varepsilon\ll1$. Then $\phi=\phi_0+\varepsilon(z_d+z_n)$ and $\nabla p(\phi)=\varepsilon p'(\phi_0)\nabla(z_d+z_n)+O(\varepsilon^2)$.
Since $\rho_{d0}=\rho_{n0}=0$ and $\nu_0$ is constant, the H1 taxis term of the neural tips, $\rho_n\cECM\nabla\nu=\varepsilon^2r_n\cECM\nabla s$, is of order $O(\varepsilon^2)$ and therefore does not enter the linearization. Moreover, $n_j\nabla(\mathcal K_jn_j)=\varepsilon n_{j0}\nabla(\mathcal K_jz_j)+O(\varepsilon^2)$. Set
\begin{gather*}
a_d:=\kappa_{d,b}g_1(c_{\mathrm{ECM},0})n_{d0}-\mu_dg(c_{\mathrm{ECM},0}),
\\
a_n:=-\kappa_{n,m}n_{n0}+\kappa_{n,b}c_{\mathrm{ECM},0},
\qquad
a_\nu:=-\lambda_\nu.
\end{gather*}
Collecting the first-order terms gives
\begin{align*}
\partial_t r_d&=D_{\rho_d}\Delta r_d+a_dr_d,\\
\partial_t z_d&=\nabla\cdot\left[D_{n_d}\nabla z_d+n_{d0}\nabla(\mathcal K_dz_d)+n_{d0}p'(\phi_0)\nabla(z_d+z_n)\right]+\kappa_{d,g}c_{\mathrm{ECM},0}r_d,\\
\partial_t r_n&=D_{\rho_n}\Delta r_n+a_nr_n,\\
\partial_t z_n&=\nabla\cdot\left[D_{n_n}\nabla z_n+n_{n0}\nabla(\mathcal K_nz_n)+n_{n0}p'(\phi_0)\nabla(z_d+z_n)\right]+\kappa_{n,g}c_{\mathrm{ECM},0}r_n,\\
\partial_t s&=D_\nu\Delta s+a_\nu s+c_{\nu,g}\bigl[g(c_{\mathrm{ECM},0})z_d-g'(c_{\mathrm{ECM},0})n_{d0}(z_d+z_n)\bigr].
\end{align*}
The corresponding linearized no-flux conditions are $\nabla r_d\cdot\mathbf n=\nabla r_n\cdot\mathbf n=\nabla s\cdot\mathbf n=0$ and
\[
\left[D_{n_j}\nabla z_j+n_{j0}\nabla(\mathcal K_jz_j)+n_{j0}p'(\phi_0)\nabla(z_d+z_n)\right]\cdot\mathbf n=0,
\qquad j\in\J.
\]
The linearized system is block lower triangular: $r_d$ and $r_n$ evolve independently, the structural variables are forced by the tip perturbations, and $s$ is forced by the structural perturbations. Hence the reaction--diffusion modes and the structural subsystem can be analyzed separately.
 
\subsubsection*{Reaction--diffusion modes.}
Let $0=\lambda_0^N<\lambda_1^N\le\lambda_2^N\le\cdots$ denote the eigenvalues of the negative Neumann Laplacian, $-\Delta\varphi_m=\lambda_m^N\varphi_m$ with $\nabla\varphi_m\cdot\mathbf n=0$ on $\partial\Omega$.
Expansion in the Neumann eigenfunctions yields the growth rates
\begin{equation}\label{eq:growth}
\sigma_{\rho_d,m}=a_d-D_{\rho_d}\lambda_m^N,
\qquad
\sigma_{\rho_n,m}=a_n-D_{\rho_n}\lambda_m^N,
\qquad
\sigma_{\nu,m}=a_\nu-D_\nu\lambda_m^N.
\end{equation}
Thus a positive value of one of these growth rates yields linear instability. Since $a_\nu=-\lambda_\nu<0$, the growth rates $\sigma_{\nu,m}$ are negative for all $m$, so that the signal never destabilizes $\mathbf u_0$. Since $\sigma_{\rho_d,m}\le\sigma_{\rho_d,0}$, $\sigma_{\rho_n,m}\le\sigma_{\rho_n,0}$, and $\sigma_{\nu,m}\le\sigma_{\nu,0}$,
diffusion only decreases the corresponding growth rates. Hence instability in these components is reaction driven and does not constitute a diffusion-induced symmetry-breaking mechanism.
 
\subsubsection*{Structural instability.}
We now restrict to the invariant subspace $r_d=r_n=0$, on which the structural equations do not involve $s$ and form a closed system for $(z_d,z_n)$.
Define the linearized structural potentials by
\begin{equation}\label{eq:xi}
\xi_j:=\frac{D_{n_j}}{n_{j0}}z_j+\mathcal K_jz_j+p'(\phi_0)(z_d+z_n),
\qquad j\in\J.
\end{equation}
Then
\begin{equation}\label{eq:struct-lin}
\partial_tz_j=n_{j0}\Delta\xi_j,
\qquad j\in\J,
\end{equation}
with $\nabla\xi_j\cdot\mathbf n=0$ on $\partial\Omega$. Consequently, $\frac{\dd}{\dd t}\int_\Omega z_j\,\dd x=0$, $j\in\J$.
We therefore consider mass-preserving perturbations in
\[
X:=L_0^2(\Omega)\times L_0^2(\Omega),
\qquad
L_0^2(\Omega):=\left\{f\in L^2(\Omega):\int_\Omega f\,\dd x=0\right\}.
\]
We denote by $\mathscr Lz:=(n_{d0}\Delta\xi_d,\,n_{n0}\Delta\xi_n)$ the linearized structural operator, so that \eqref{eq:struct-lin} reads $\partial_tz=\mathscr Lz$.
The quadratic form associated with the structural linearization is
\begin{align}
\mathcal Q[z_d,z_n]
:={}&
\frac{D_{n_d}}{n_{d0}}\|z_d\|_{L^2(\Omega)}^2
+
\frac{D_{n_n}}{n_{n0}}\|z_n\|_{L^2(\Omega)}^2\nonumber\\
&+
\int_\Omega z_d\,\mathcal K_dz_d\,\dd x
+
\int_\Omega z_n\,\mathcal K_nz_n\,\dd x
+
p'(\phi_0)\|z_d+z_n\|_{L^2(\Omega)}^2.
\label{eq:Q}
\end{align}
The diffusion terms and the pressure contribution are nonnegative. Hence a negative direction of $\mathcal Q$ can only be generated by the nonlocal interaction terms.
 
Let $A_N=-\Delta$ denote the positive Neumann Laplacian on $L_0^2(\Omega)$ and define
\begin{equation*}
\mathcal N[z]
:=
\frac1{n_{d0}}\langle A_N^{-1}z_d,z_d\rangle_{L^2(\Omega)}
+
\frac1{n_{n0}}\langle A_N^{-1}z_n,z_n\rangle_{L^2(\Omega)}.
\end{equation*}
Then $\mathcal N[z]>0$ for every $z\in X\setminus\{0\}$.
Let $\mathcal X:=H^{-1}_{N,0}(\Omega)\times H^{-1}_{N,0}(\Omega)$, where $H^{-1}_{N,0}(\Omega)$ is the completion of $L_0^2(\Omega)$ in the norm $\langle A_N^{-1}f,f\rangle_{L^2(\Omega)}^{1/2}$, be equipped with the weighted inner product
\[
(z,y)_{\mathcal X}
:=
\frac1{n_{d0}}\langle A_N^{-1}z_d,y_d\rangle_{L^2(\Omega)}
+
\frac1{n_{n0}}\langle A_N^{-1}z_n,y_n\rangle_{L^2(\Omega)},
\]
so that $\mathcal N[z]=\|z\|_{\mathcal X}^2$ for $z\in X$.
 
\begin{lemma}[Structural instability criterion]
Let $\sigma_{\mathrm{str}}$ denote the spectral bound of the linearized structural operator $\mathscr L$ on the zero-mean subspace $X$. Then
\begin{equation}\label{eq:spectral}
\sigma_{\mathrm{str}}
=
\sup_{z\in X\setminus\{0\}}
\left(-\frac{\mathcal Q[z_d,z_n]}{\mathcal N[z]}\right).
\end{equation}
Consequently,
\begin{equation}\label{eq:criterion}
\sigma_{\mathrm{str}}>0
\quad\Longleftrightarrow\quad
\mathcal Q[z_d,z_n]<0
\quad\text{for some }z\in X.
\end{equation}
\end{lemma}
 
\begin{proof}
The symmetry of $V_j$ implies that $\mathcal K_j$ is self-adjoint on
$L^2(\Omega)$. Moreover,
$V_j\in W^{1,\infty}(\Omega-\Omega)$ implies that $\mathcal K_j$ is
compact on $L^2(\Omega)$. Hence, for every $\varepsilon>0$, there exists
$C_\varepsilon>0$ such that
\begin{equation}
\label{eq:compactness-K-Hminus1}
\left|
\int_\Omega f\,\mathcal K_jf\,\dd x
\right|
\le
\varepsilon\|f\|_{L^2(\Omega)}^2
+
C_\varepsilon
\|f\|_{H^{-1}_{N,0}(\Omega)}^2,
\qquad
f\in L_0^2(\Omega).
\end{equation}
Let $\mathfrak q:X\times X\to\mathbb R$ denote the symmetric bilinear
form associated with $\mathcal Q$, namely
\begin{align*}
\mathfrak q(z,y)
:={}&
\frac{D_{n_d}}{n_{d0}}
\int_\Omega z_dy_d\,\dd x
+
\frac{D_{n_n}}{n_{n0}}
\int_\Omega z_ny_n\,\dd x
+
\int_\Omega y_d\,\mathcal K_dz_d\,\dd x
+
\int_\Omega y_n\,\mathcal K_nz_n\,\dd x
\\
&+
p'(\phi_0)
\int_\Omega
(z_d+z_n)(y_d+y_n)\,\dd x .
\end{align*}
Then $\mathfrak q(z,z)=\mathcal Q[z_d,z_n]$. Using \eqref{eq:compactness-K-Hminus1} and choosing
$\varepsilon>0$ sufficiently small, we obtain constants $c,C>0$ such
that $\mathfrak q(z,z)+C\|z\|_{\mathcal X}^2\ge c\|z\|_{L^2(\Omega)^2}^2$ for $z\in X$. Conversely, the boundedness of $\mathcal K_d$ and $\mathcal K_n$ on
$L^2(\Omega)$ gives $|\mathfrak q(z,z)|\le C\|z\|_{L^2(\Omega)^2}^2$.
Thus the corresponding shifted form norm is equivalent to the
$L^2(\Omega)^2$-norm on $X=L_0^2(\Omega)\times L_0^2(\Omega)$.
Hence $\mathfrak q$ is a closed, symmetric, and semibounded form on the Hilbert
space $\mathcal X$, with dense form domain $X$. Moreover, $X\hookrightarrow\hookrightarrow\mathcal X$, so the associated self-adjoint operator has compact resolvent; see, e.g.,
\cite[Chapter~1]{Ouhabaz2005}.
For sufficiently regular $z$ and every $y\in X$, $(\mathscr L z,y)_{\mathcal X}=-\mathfrak q(z,y)$.
Hence the structural linearization is the negative of the self-adjoint
operator associated with $\mathfrak q$. The Rayleigh--Ritz principle then yields
\eqref{eq:spectral}, and \eqref{eq:criterion} follows.
\end{proof}
 
The instability mechanism is particularly transparent for anti-phase structural perturbations. Let $z_d=\psi$, $z_n=-\psi$, $0\neq\psi\in L_0^2(\Omega)$.
Then the total occupied fraction is unchanged at first order, and the pressure contribution vanishes. Hence
\begin{equation*}
\mathcal Q[\psi,-\psi]
=
\left(\frac{D_{n_d}}{n_{d0}}+\frac{D_{n_n}}{n_{n0}}\right)
\|\psi\|_{L^2(\Omega)}^2
+
\int_\Omega \psi(\mathcal K_d+\mathcal K_n)\psi\,\dd x.
\end{equation*}
Therefore the sufficient condition
\begin{equation*}
\int_\Omega \psi(\mathcal K_d+\mathcal K_n)\psi\,\dd x
<
-\left(\frac{D_{n_d}}{n_{d0}}+\frac{D_{n_n}}{n_{n0}}\right)
\|\psi\|_{L^2(\Omega)}^2
\end{equation*}
for some nonzero $\psi\in L_0^2(\Omega)$ implies structural instability.
 
Thus diffusion opposes spatial heterogeneity, while the singular pressure penalizes perturbations of the total occupied fraction. For anti-phase perturbations the pressure contribution vanishes, and instability results from the competition between structural diffusion and the nonlocal interactions.
 
Combining \eqref{eq:growth} and \eqref{eq:criterion}, the homogeneous state is linearly unstable whenever either a reaction--diffusion growth rate is positive or $\mathcal Q$ possesses a negative direction. In the latter case the structural part of the unstable perturbation belongs to $X$ and is therefore nonconstant and mass-preserving. This proves the spatial symmetry-breaking statement in the theorem.
 
\begin{remark}[Hypothesis H2]
Under H2, the structural subsystem and criterion \eqref{eq:criterion} are unchanged. Only the neural-tip linearization becomes
\[
\partial_t r_n
=
D_{\rho_n}\Delta r_n
-
\chi_{\mathrm H2}\nabla\cdot(r_n\nabla\gamma)
+
a_nr_n.
\]
Writing $r_n=e^{\chi_{\mathrm H2}\gamma/D_{\rho_n}}u$, the flux becomes $D_{\rho_n}\nabla r_n-\chi_{\mathrm H2}r_n\nabla\gamma=D_{\rho_n}e^{\chi_{\mathrm H2}\gamma/D_{\rho_n}}\nabla u$. Hence the drift--diffusion operator with no-flux boundary conditions is self-adjoint and nonpositive in $L^2(\Omega)$ with the weight $e^{-\chi_{\mathrm H2}\gamma/D_{\rho_n}}$, and, since $\Omega$ is connected, its principal eigenvalue is $0$, with eigenfunction $e^{\chi_{\mathrm H2}\gamma/D_{\rho_n}}$. Consequently, the spectral bound of the neural-tip block under H2 equals $a_n=\sigma_{\rho_n,0}$, as under H1, and Theorem~\ref{StabilityAnalysis} remains valid with the H1 system replaced by the H2 system.
\end{remark}
 
\section{Numerical simulations}
\label{sec:numerical_results}
 
We illustrate the analytical results with numerical simulations and show the qualitative behavior of the model. All computations are performed on $\Omega=(0,1)^2$, which does not satisfy the boundary regularity in (A1), using a uniform $96\times96$ Cartesian finite-volume grid with no-flux boundary conditions. The nominal time step is $\Delta t=5\times10^{-3}$ for the entropy and stability experiments and $\Delta t=2.5\times10^{-3}$ for the morphogenesis simulations. The structural equations are discretized in entropy variables using logarithmic face means and a cellwise inversion of the entropy map, so that $n_d,n_n>0$ and $\phi<1$ hold at the discrete level without clipping, while the taxis terms are treated by upwind finite-volume fluxes. The nonlocal interactions are generated by Gaussian repulsion--attraction kernels 
\begin{equation}
\label{eq:num_kernel}
    V_j(r)
    =
    C_{j,\mathrm{rep}}
    \exp\left(-\frac{|r|^2}{2\ell_{j,\mathrm{rep}}^2}\right)
    -
    C_{j,\mathrm{att}}
    \exp\left(-\frac{|r|^2}{2\ell_{j,\mathrm{att}}^2}\right).
\end{equation}
In the stability experiments, the discrete convolution is modified on constants only, so that it maps constants to constants, as required by \eqref{eq:kernel-ass}; the morphogenesis simulations use the uncorrected convolution.
All parameters are dimensionless and chosen for illustration; they are listed in Tables~\ref{tab:num_parameters_struct} and~\ref{tab:num_parameters}. For the stability experiment,
\[
    n_d^*=n_n^*=0.18,
    \qquad
    n_d^0=n_d^*+\varepsilon\xi,
    \qquad
    n_n^0=n_n^*-\varepsilon\xi,
    \qquad
    \varepsilon=2\times10^{-3},
\]
where $\xi$ is a deterministic mean-zero multimodal perturbation, a combination of six Neumann eigenfunctions $\cos(k\pi x)\cos(l\pi y)$ with $k,l\le4$. The damped and the unstable regime differ only in the strength $C_{j,\mathrm{att}}$ of the attraction.
 
\begin{table}[htbp]
    \caption{Parameters of the entropy and stability experiments. In the entropy simulation, the nonlocal interactions are switched off.}
    \label{tab:num_parameters_struct}
    \centering
    \small
    \begin{tabular}{lll}
        \hline
        & Entropy & Stability \\
        \hline
        $D_{n_d}$, $D_{n_n}$ & $5\times10^{-3}$, $7\times10^{-3}$ & $2\times10^{-4}$, $2\times10^{-4}$ \\
        $\alpha_p$ & $5\times10^{-2}$ & $2\times10^{-2}$ \\
        $n_v$ & $0.1$ & $0.08$ \\
        $C_{j,\mathrm{rep}}$ & $0$ & $2\times10^{-3}$ \\
        $\ell_{j,\mathrm{rep}}$ & -- & $0.035$ \\
        $C_{j,\mathrm{att}}$ & $0$ & $1.5\times10^{-3}$ (damped), $6\times10^{-2}$ (unstable) \\
        $\ell_{j,\mathrm{att}}$ & -- & $0.18$ \\
        final time & $10$ & $60$ \\
        \hline
    \end{tabular}
\end{table}
 
\begin{figure}[htbp]
    \centering
    \makebox[0.31\textwidth][c]{$t=0$}\hfill
    \makebox[0.31\textwidth][c]{$t=2.5$}\hfill
    \makebox[0.31\textwidth][c]{$t=4$}

    \vspace{2mm}

    \begin{subfigure}[t]{0.31\textwidth}
        \centering
        \includegraphics[width=\linewidth]{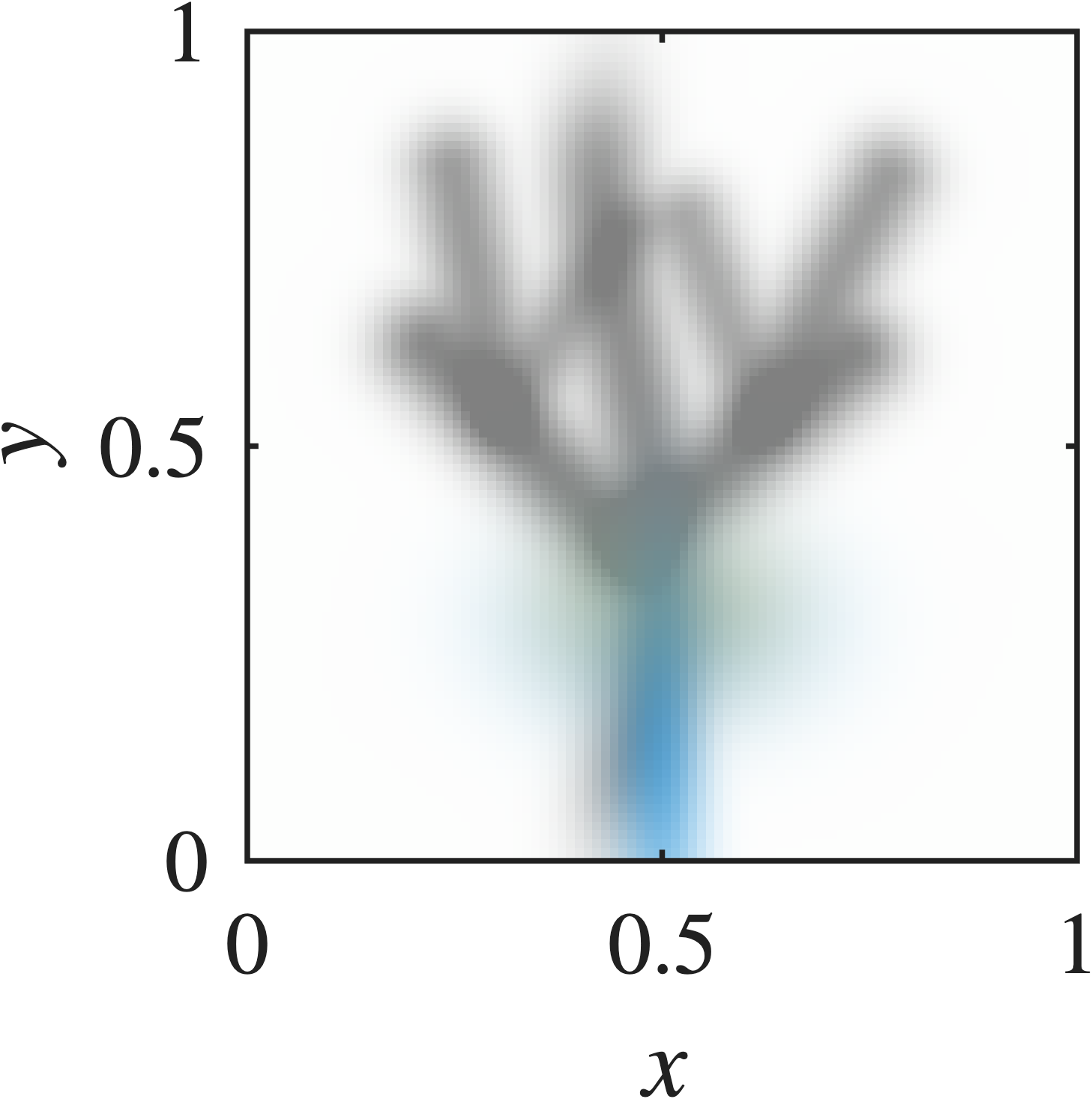}
        \caption{H1}
    \end{subfigure}\hfill
    \begin{subfigure}[t]{0.31\textwidth}
        \centering
        \includegraphics[width=\linewidth]{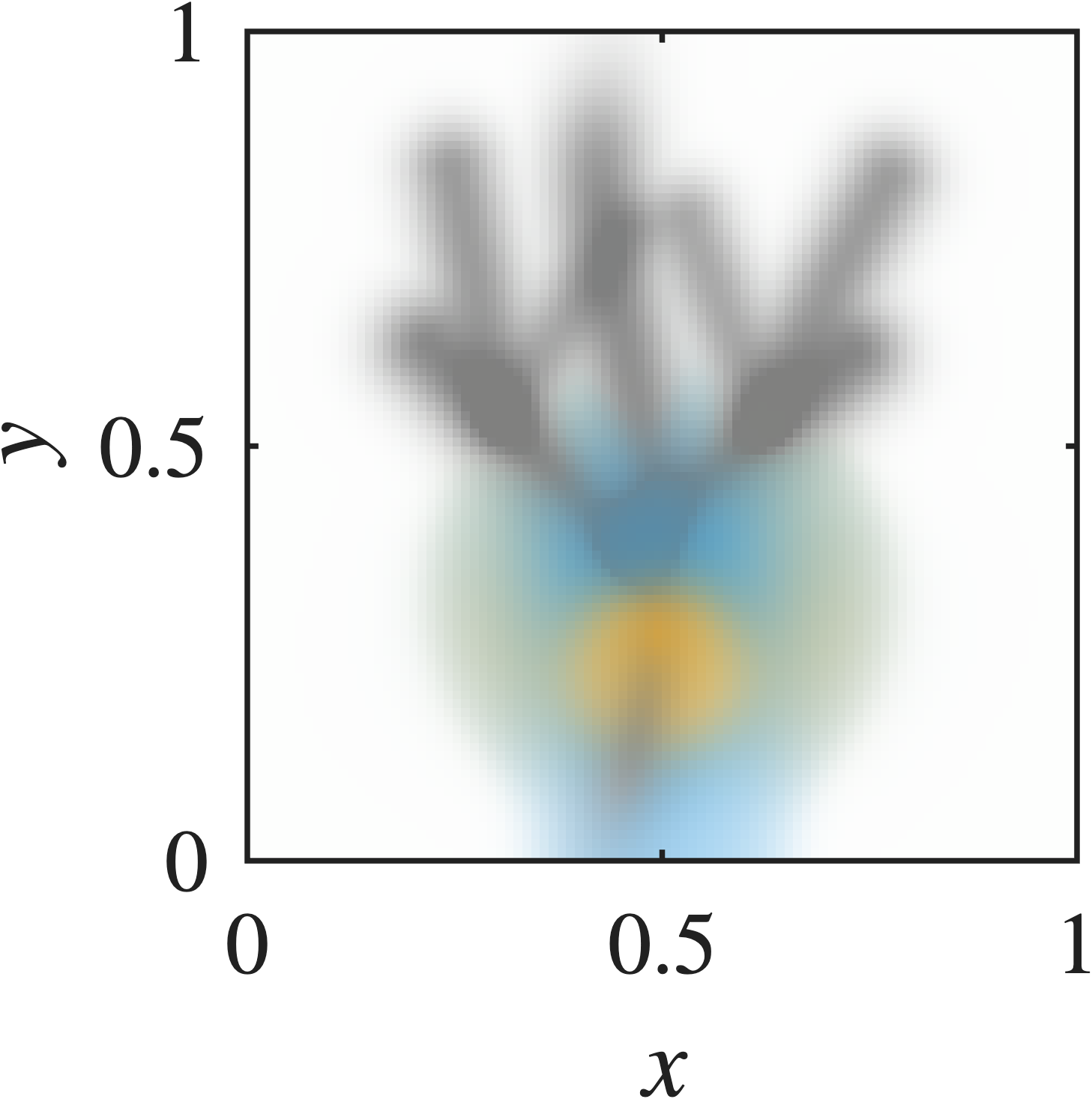}
        \caption{H1}
    \end{subfigure}\hfill
    \begin{subfigure}[t]{0.31\textwidth}
        \centering
        \includegraphics[width=\linewidth]{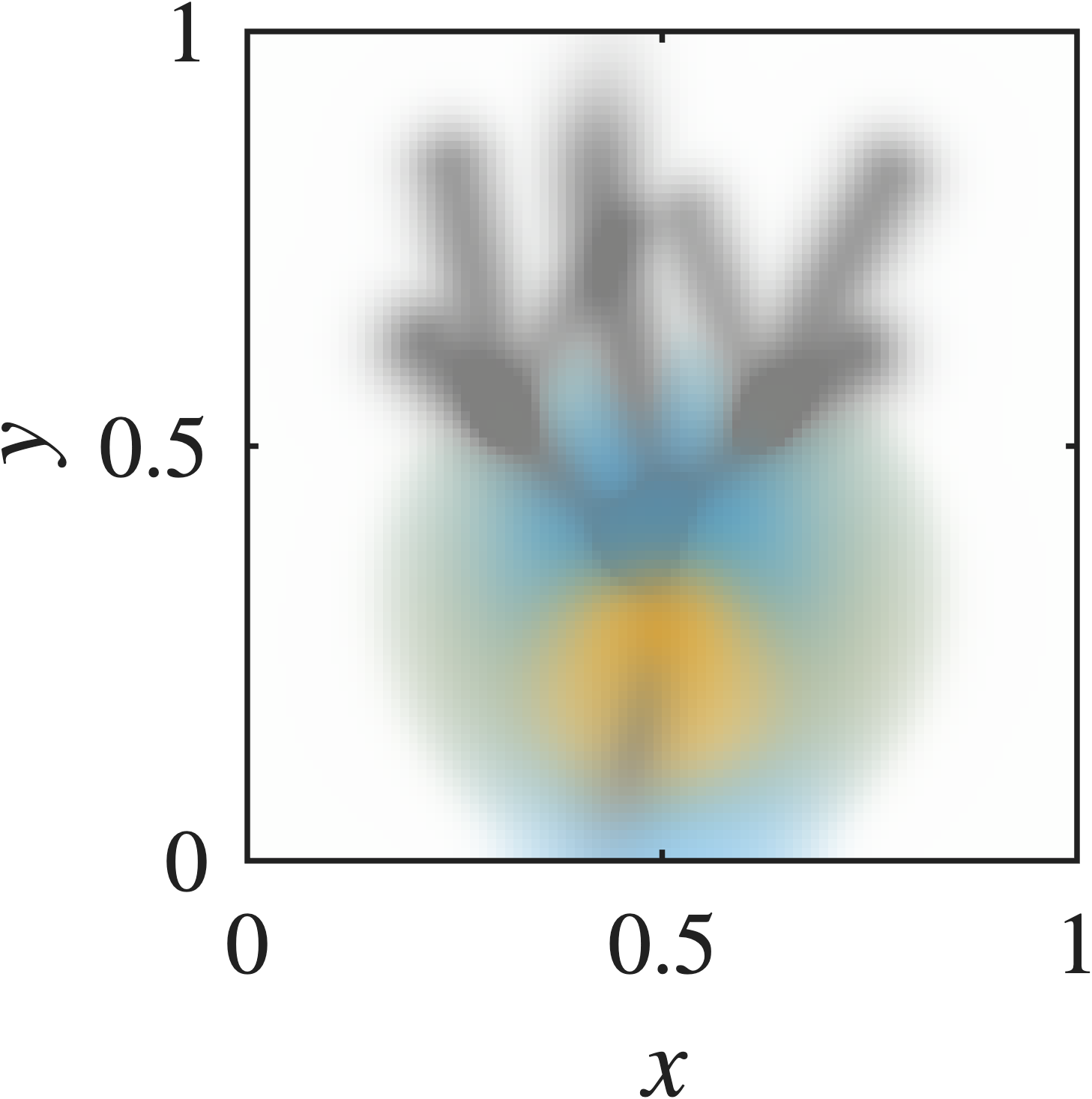}
        \caption{H1}
    \end{subfigure}

    \medskip

    \begin{subfigure}[t]{0.31\textwidth}
        \centering
        \includegraphics[width=\linewidth]{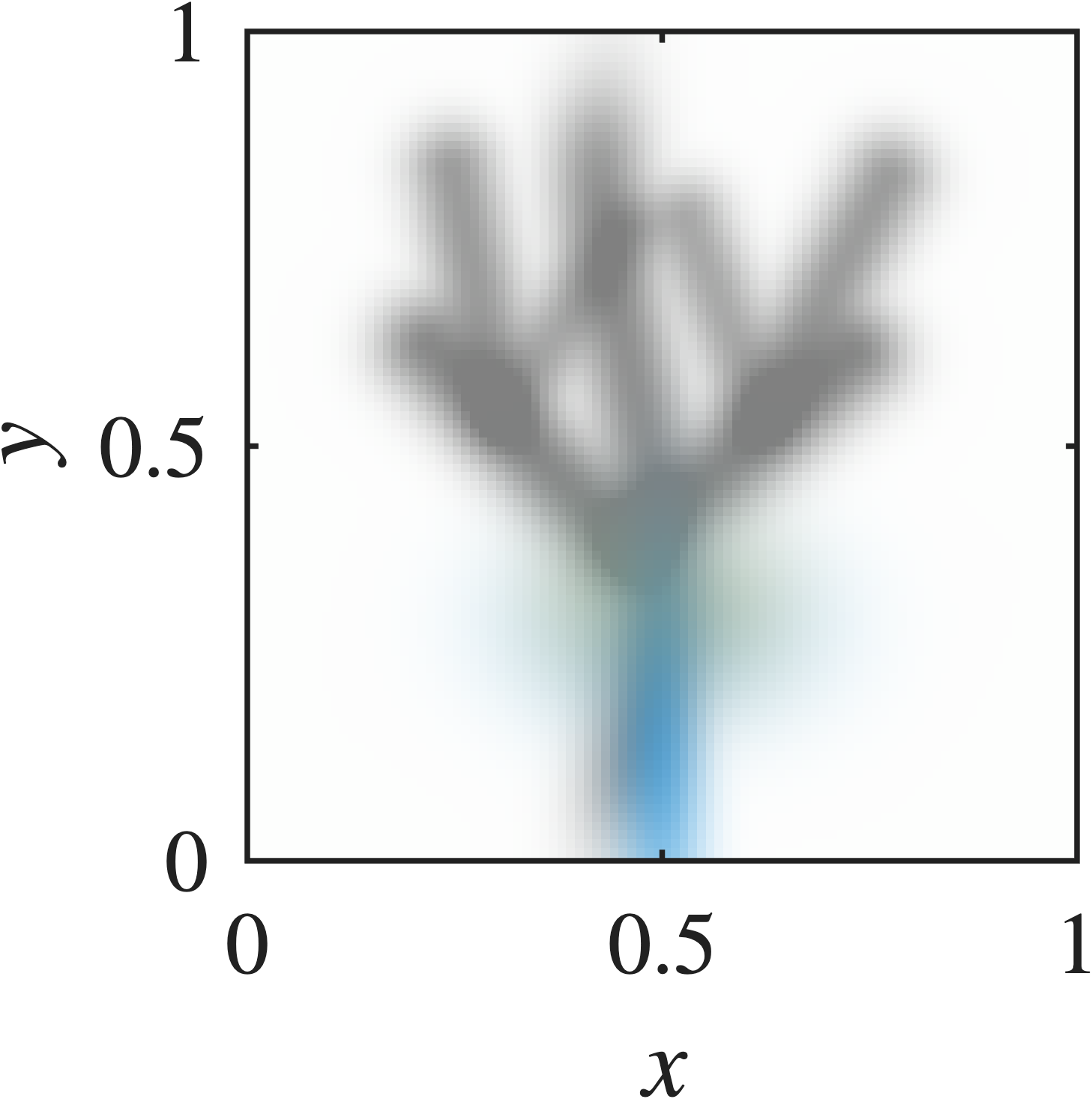}
        \caption{H2}
    \end{subfigure}\hfill
    \begin{subfigure}[t]{0.31\textwidth}
        \centering
        \includegraphics[width=\linewidth]{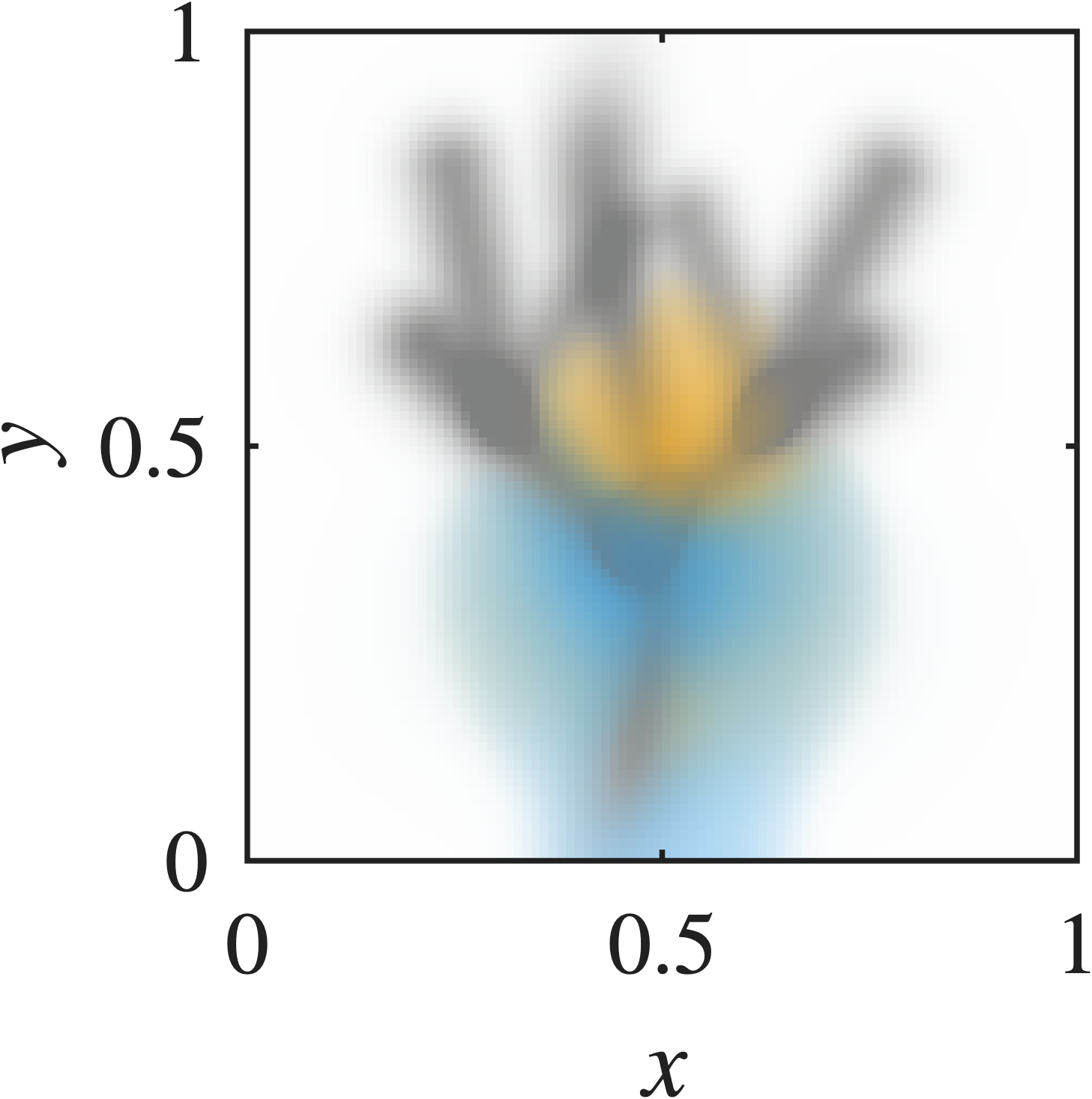}
        \caption{H2}
    \end{subfigure}\hfill
    \begin{subfigure}[t]{0.31\textwidth}
        \centering
        \includegraphics[width=\linewidth]{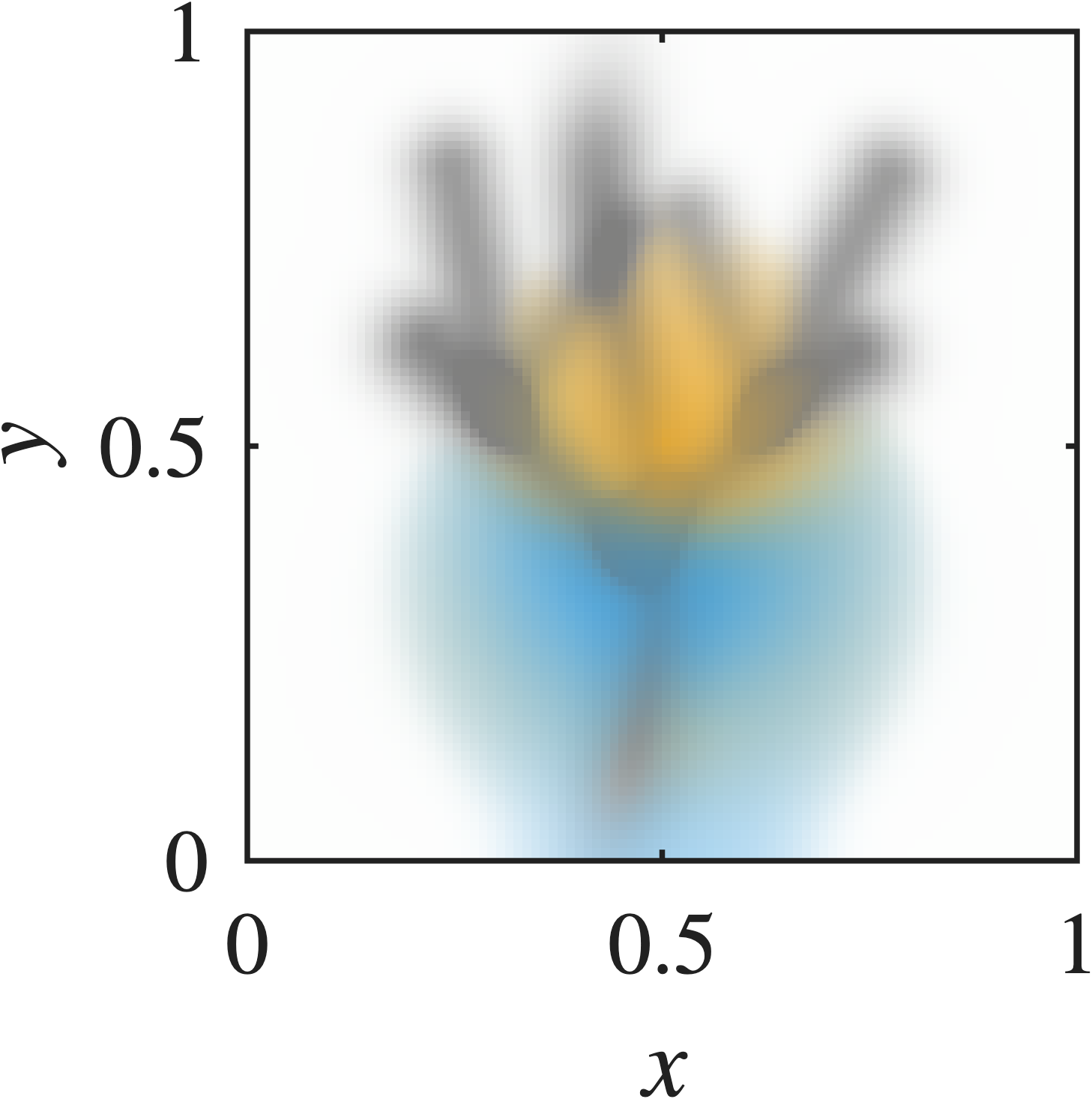}
        \caption{H2}
    \end{subfigure}

    \medskip

    \includegraphics[width=0.78\textwidth]{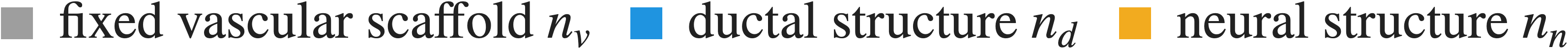}
    \caption{Morphogenetic evolution on the same prescribed vascular scaffold under hypotheses H1 (A--C) and H2 (D--F). The simulations use the same initial data, model parameters, discretization, and vascular scaffold; only the neural guidance mechanism differs.  The vascular scaffold $n_v$ is prescribed and not generated by the model.}
    \label{fig:morphogenesis}
\end{figure}

In the morphogenesis simulations, the vascular fraction $n_v$ is a prescribed, smooth, branched tree, the initial ductal and neural structures and their tips are located near the bottom of the domain, and the initial signal is in local equilibrium with the initial ductal structure, $\nu^0=c_{\nu,g}g(1-\phi^0)n_d^0/\lambda_\nu$.
Under H2, $\gamma$ is a smoothed branched field, independent of $n_v$.
Figure~\ref{fig:morphogenesis} shows the evolution of the ductal and neural structures under hypotheses H1 and H2 on the same prescribed vascular scaffold. 
Since the ductal tips are not guided, the ductal structure grows by random tip motion and branching. The two guidance mechanisms lead to clearly different neural distributions. Under H1, the neural tips are attracted by the signal produced in the central ductal area, and the neural structure develops around the initial ductal bud. Under H2, the neural tips follow the vascular guidance field, and the neural structure develops in the central region of the vascular scaffold, above the ductal structure. Because the networks compete for space, the ductal structure also differs: under H1 it extends further into the central region, which under H2 is occupied by the neural structure. At the final time, the relative $L^2$ difference between the two hypotheses is about $134\%$ for $n_n$ and $46\%$ for $n_d$; since the two neural fractions have almost the same $L^2$ norm, this means that they occupy largely different regions.
In both cases, the ductal and neural fractions remain smooth distributions and do not form sharp networks; the branched structure in Figure~\ref{fig:morphogenesis} is the prescribed vascular scaffold. We discuss this limitation in Section~\ref{sec:discussion}.
 
\begin{table}[htbp]
    \caption{Parameters of the morphogenesis simulations. The regulatory function is $g(c)=\frac12[1-\tanh(10(c-0.62))]$.}
    \label{tab:num_parameters}
    \centering
    \small
    \setlength{\tabcolsep}{4pt}
    \begin{tabular}{llllll}
        \hline
        $D_{\rho_d}$ & $3\times10^{-4}$ & $D_{\rho_n}$ & $4\times10^{-4}$ & $D_\nu$ & $2.5\times10^{-4}$ \\
        $D_{n_d}$ & $2.5\times10^{-4}$ & $D_{n_n}$ & $3\times10^{-4}$ & $\alpha_p$ & $3\times10^{-2}$ \\
        $\chi_{\mathrm{H1}},\chi_{\mathrm{H2}}$ & $0.40$ & $\mu_d$ & $0.08$ & $\kappa_{n,g}$ & $0.75$\\
        $\kappa_{d,b}$ & $0.90$  & $\kappa_{d,g}$ & $1.10$ & $n_v$ & $[0.025,0.165]$ \\
        $\kappa_{n,b}$ & $0.35$ & $\kappa_{n,m}$ & $0.10$  \\
       $c_{\nu,g}$ & $1.0$ & $\lambda_\nu$ & $0.025$  \\
$C_{d,\mathrm{rep}},\ell_{d,\mathrm{rep}}$ & $10^{-2},\,0.035$ & $C_{d,\mathrm{att}},\ell_{d,\mathrm{att}}$ & $2.5\times10^{-2},\,0.15$ & & \\
        $C_{n,\mathrm{rep}},\ell_{n,\mathrm{rep}}$ & $8\times10^{-3},\,0.04$ & $C_{n,\mathrm{att}},\ell_{n,\mathrm{att}}$ & $2\times10^{-2},\,0.16$ & & \\
        \hline
    \end{tabular}
\end{table}
 
\begin{figure}[htbp]
    \centering
    \includegraphics[width=0.75\textwidth]{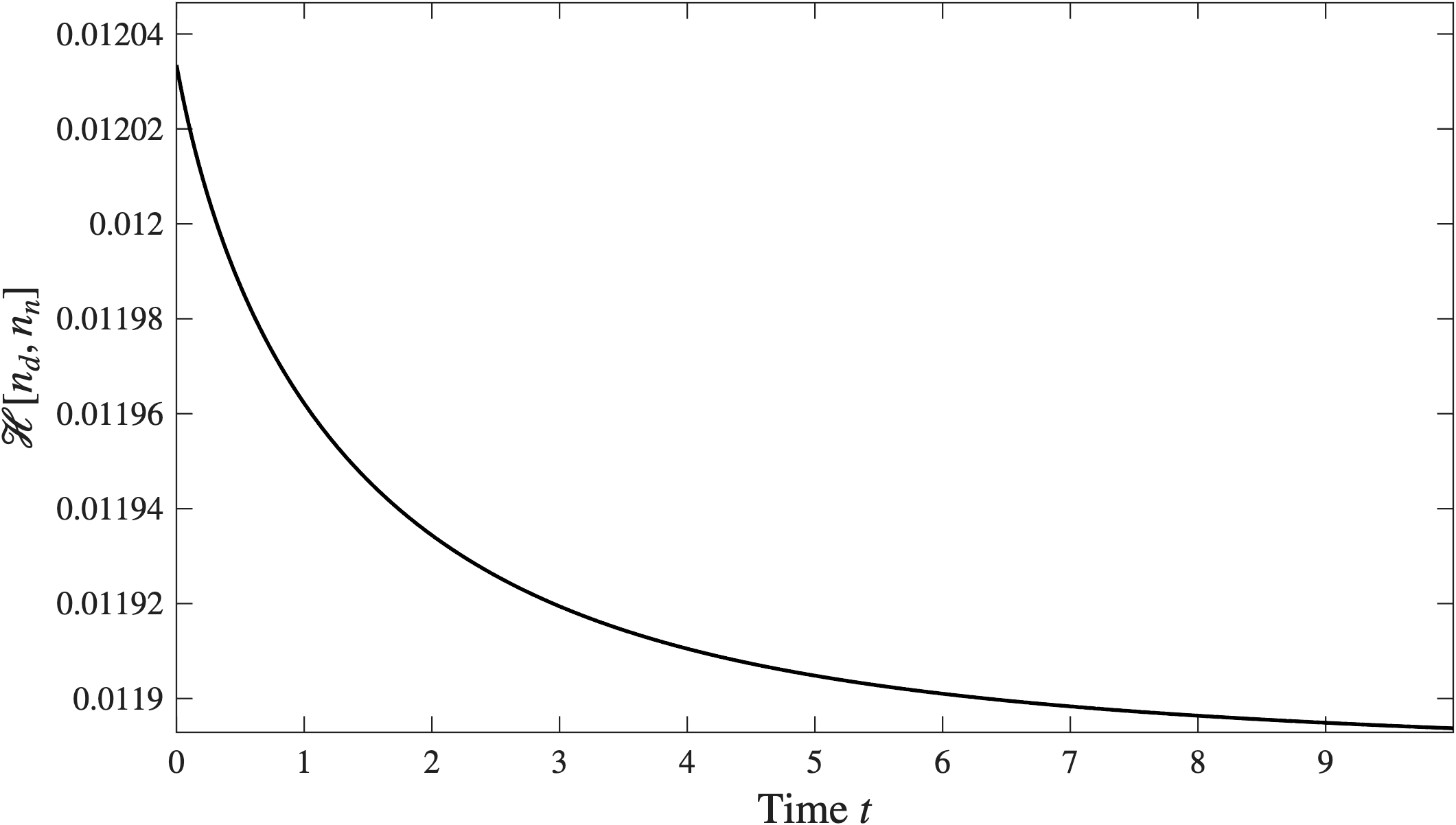}
    \caption{Evolution of the discrete structural entropy. The entropy decreases monotonically over the simulated time interval.}
    \label{fig:entropy_numerical}
\end{figure}

The numerical experiments also support the analytical structure of the model. For the entropy experiment, we isolate the structural pressure--diffusion subsystem by switching off the source and nonlocal interaction terms, with two Gaussian bumps centered at $(0.32,0.5)$ and $(0.68,0.5)$ as initial data. Figure~\ref{fig:entropy_numerical} then shows monotone decay of the discrete structural entropy, consistently with the corresponding entropy-dissipation structure.
 
\begin{figure}[htbp]
    \centering
    \begin{minipage}[c]{0.89\textwidth}
        \centering
        \begin{tabular}{@{}c@{\hspace{1mm}}c@{\hspace{2mm}}c@{\hspace{2mm}}c@{\hspace{2mm}}c@{}}
            & $t=0$ & $t=20$ & $t=40$ & $t=60$ \\[1mm]
            \rotatebox{90}{\small (a) Damped}
            & \includegraphics[width=0.175\textwidth]{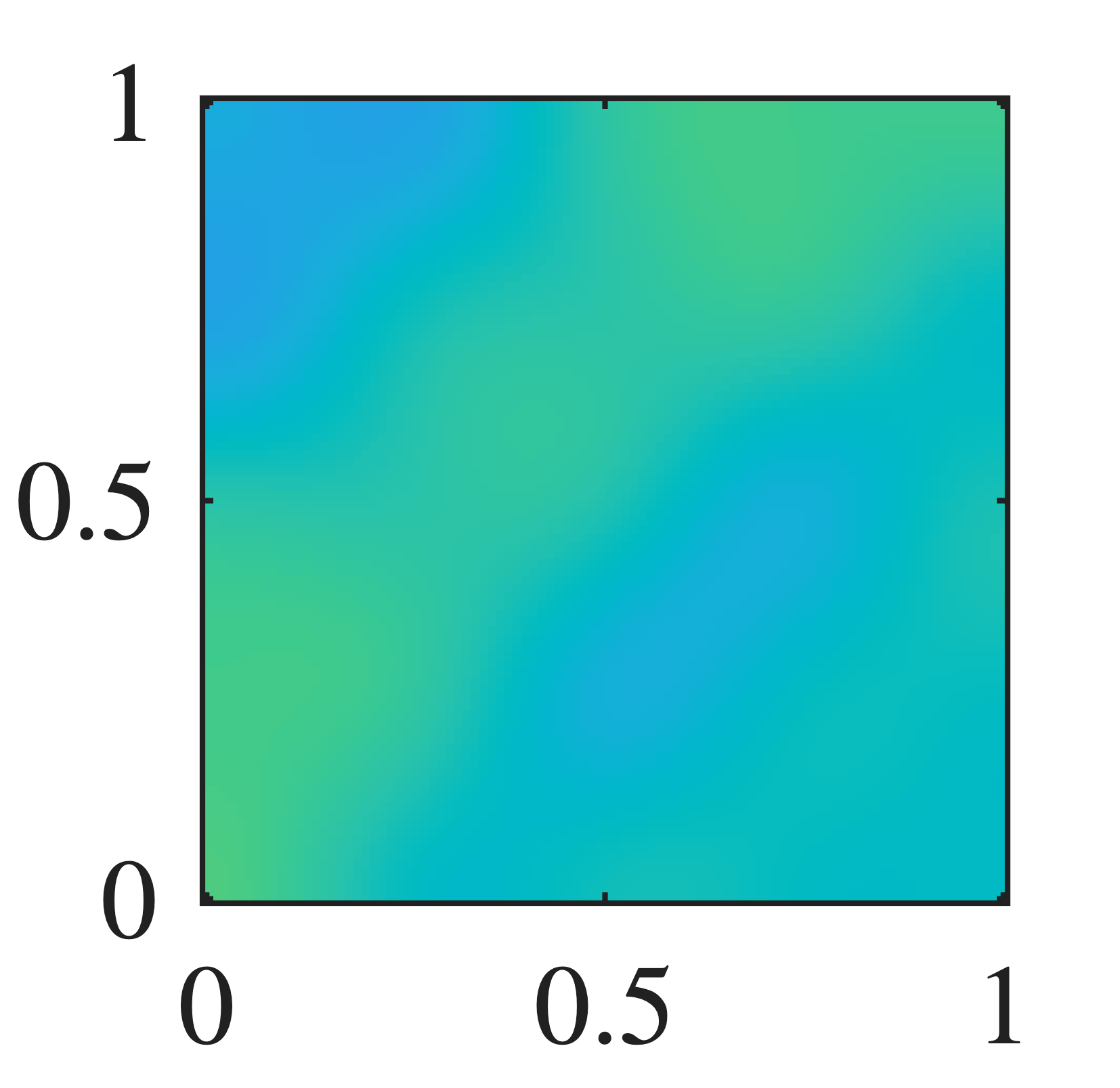}
            & \includegraphics[width=0.175\textwidth]{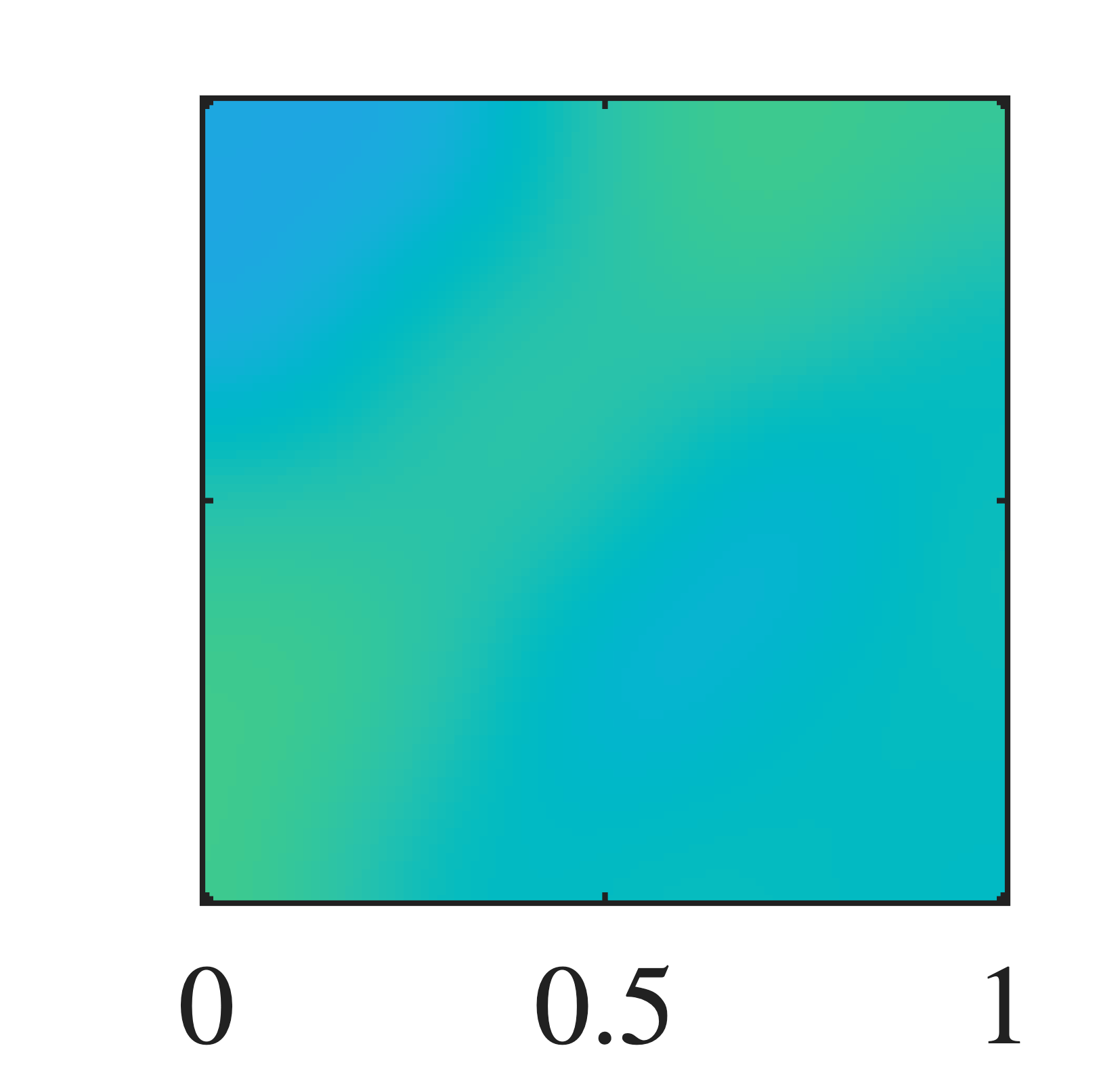}
            & \includegraphics[width=0.175\textwidth]{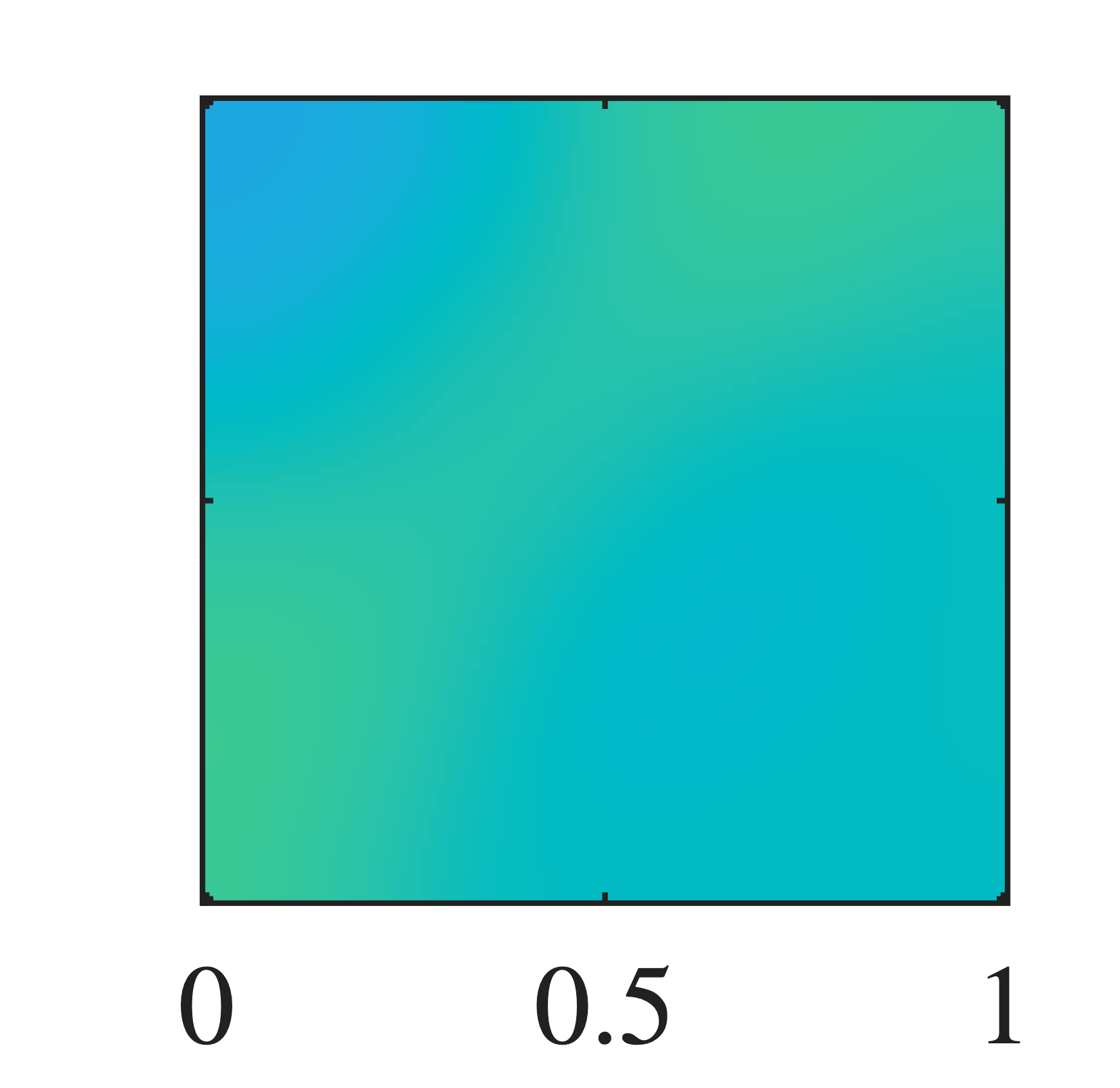}
            & \includegraphics[width=0.175\textwidth]{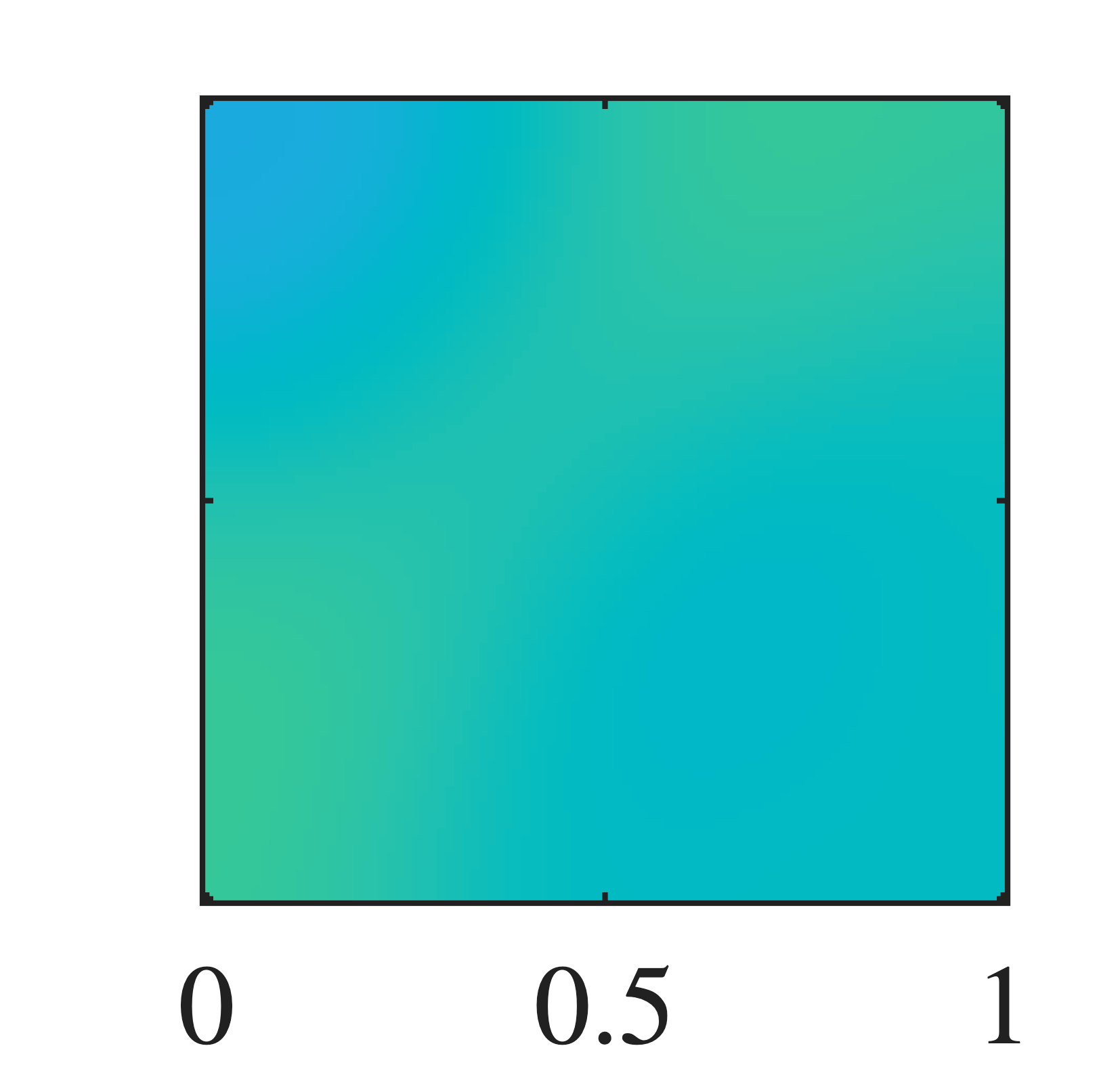}
            \\[2mm]
            \rotatebox{90}{\small (b) Unstable}
            & \includegraphics[width=0.175\textwidth]{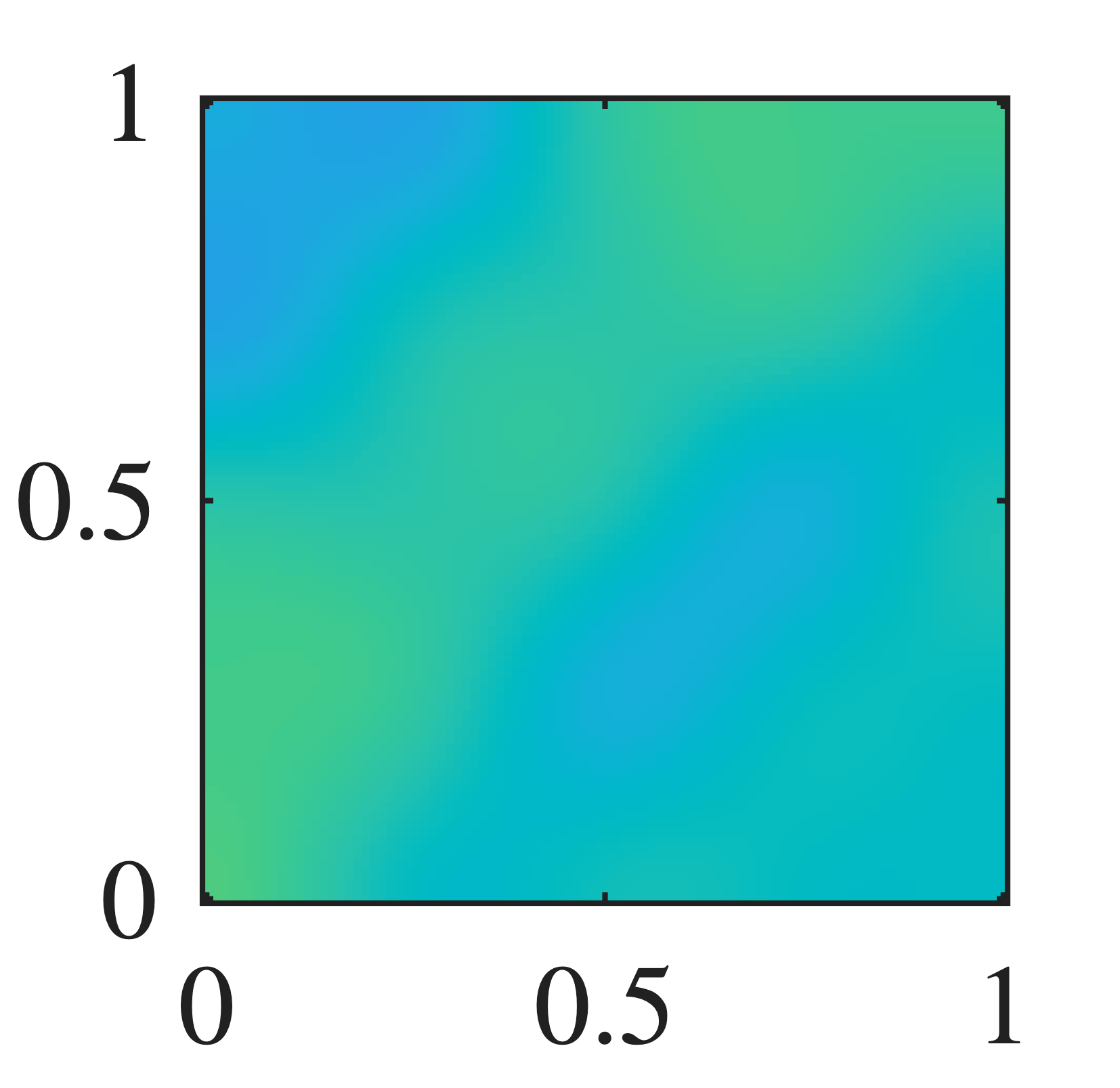}
            & \includegraphics[width=0.175\textwidth]{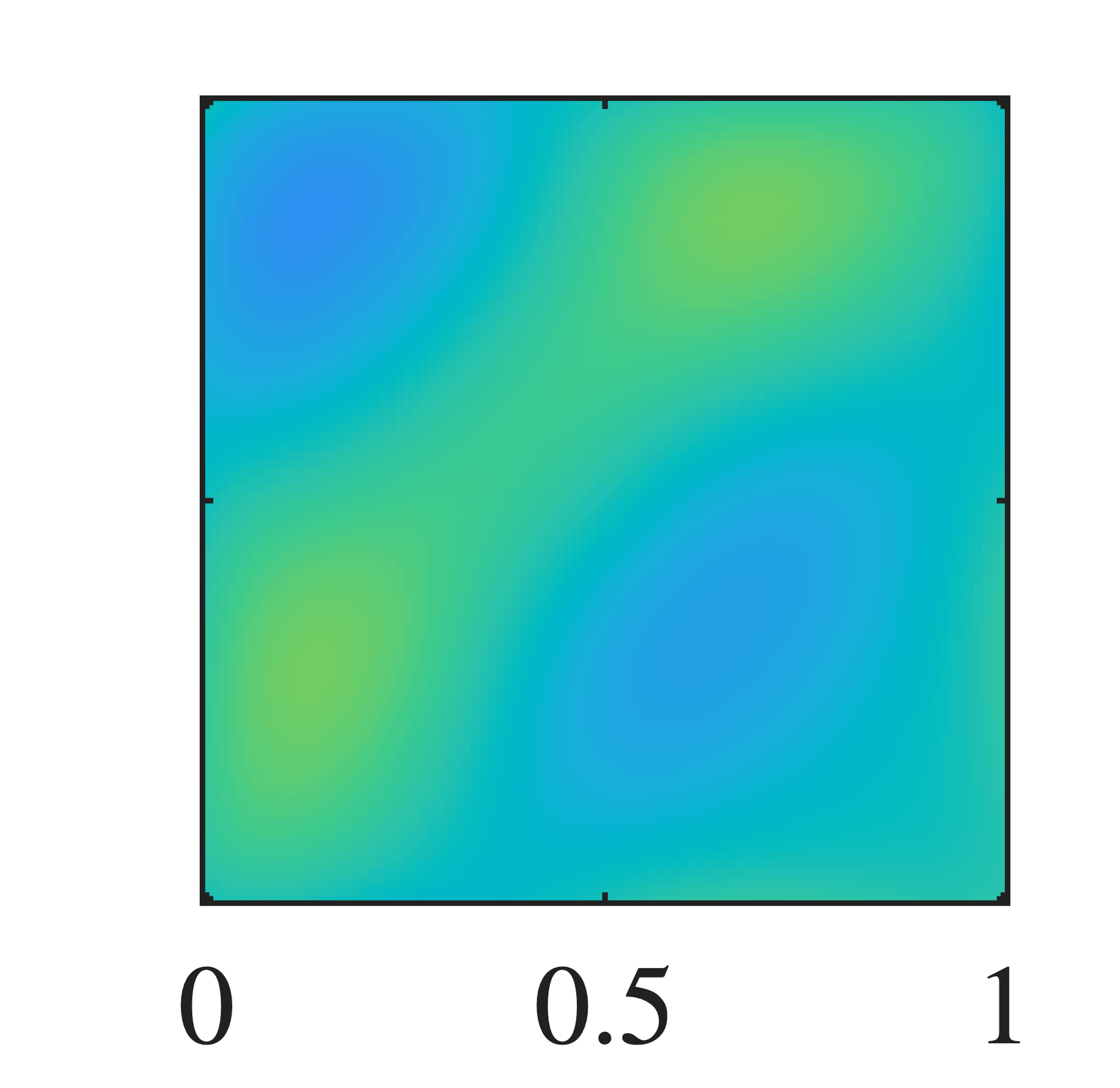}
            & \includegraphics[width=0.175\textwidth]{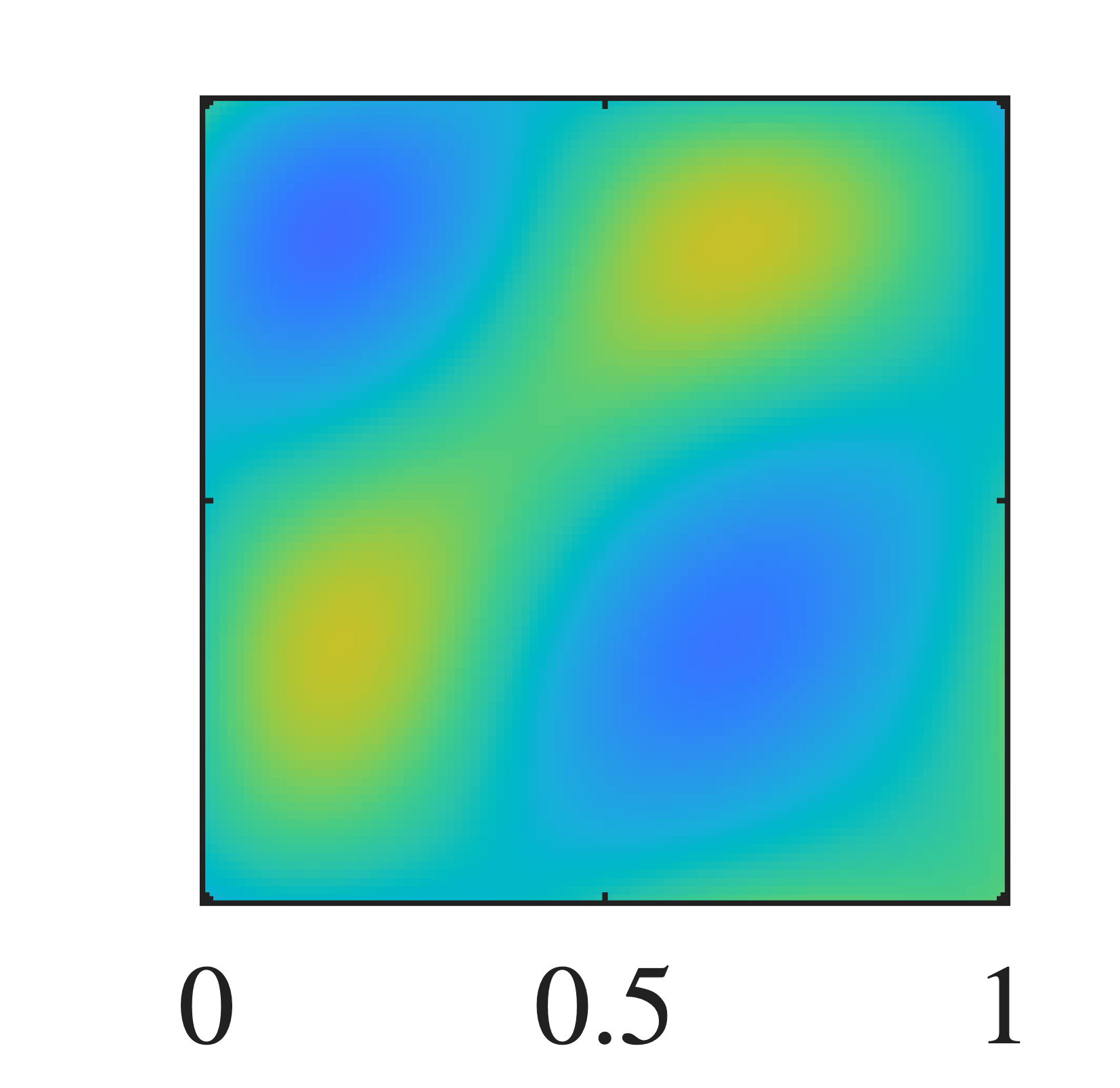}
            & \includegraphics[width=0.175\textwidth]{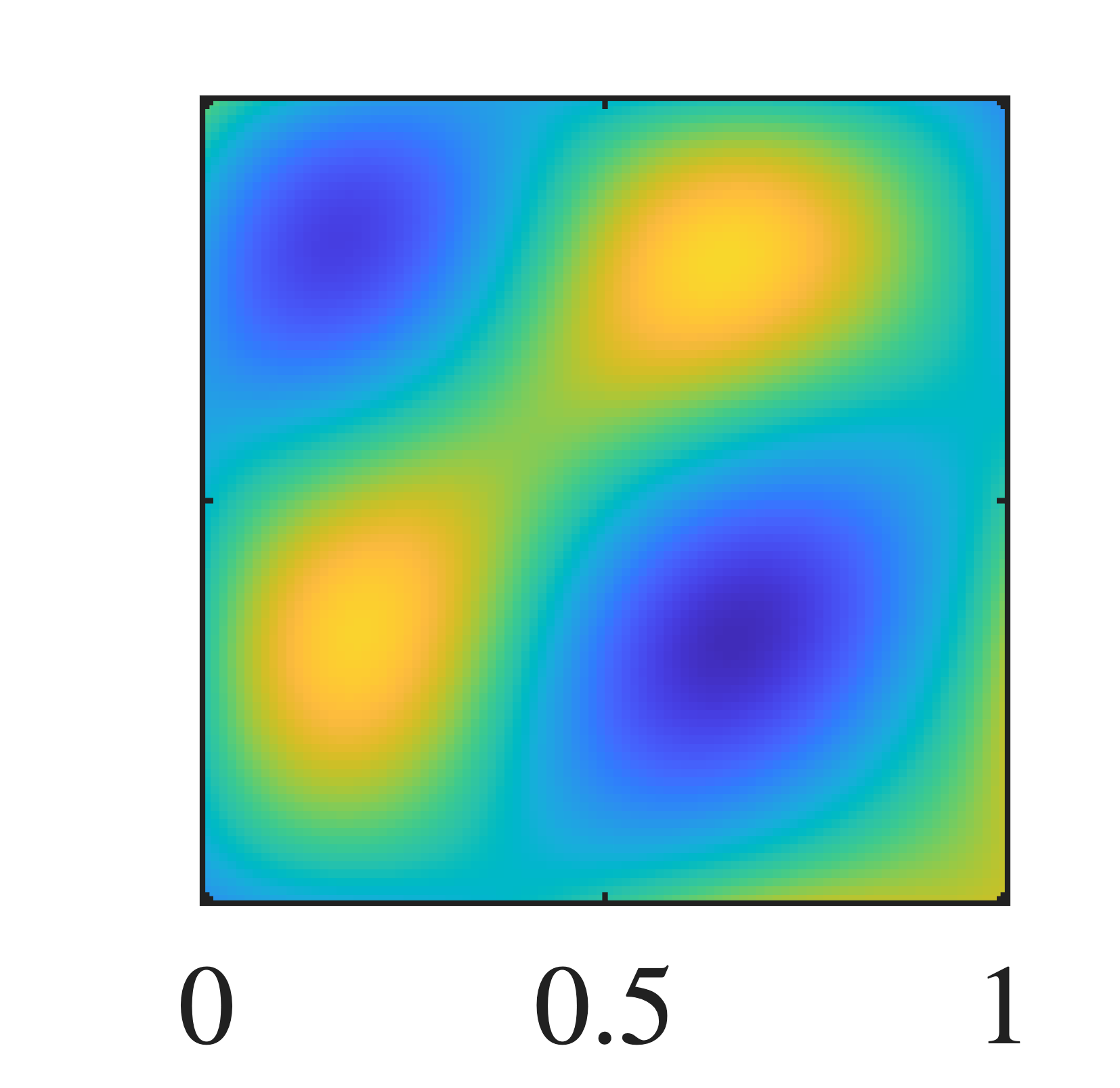}
        \end{tabular}
    \end{minipage}%
    \begin{minipage}[c]{0.09\textwidth}
        \centering
        \includegraphics[height=6.15cm]{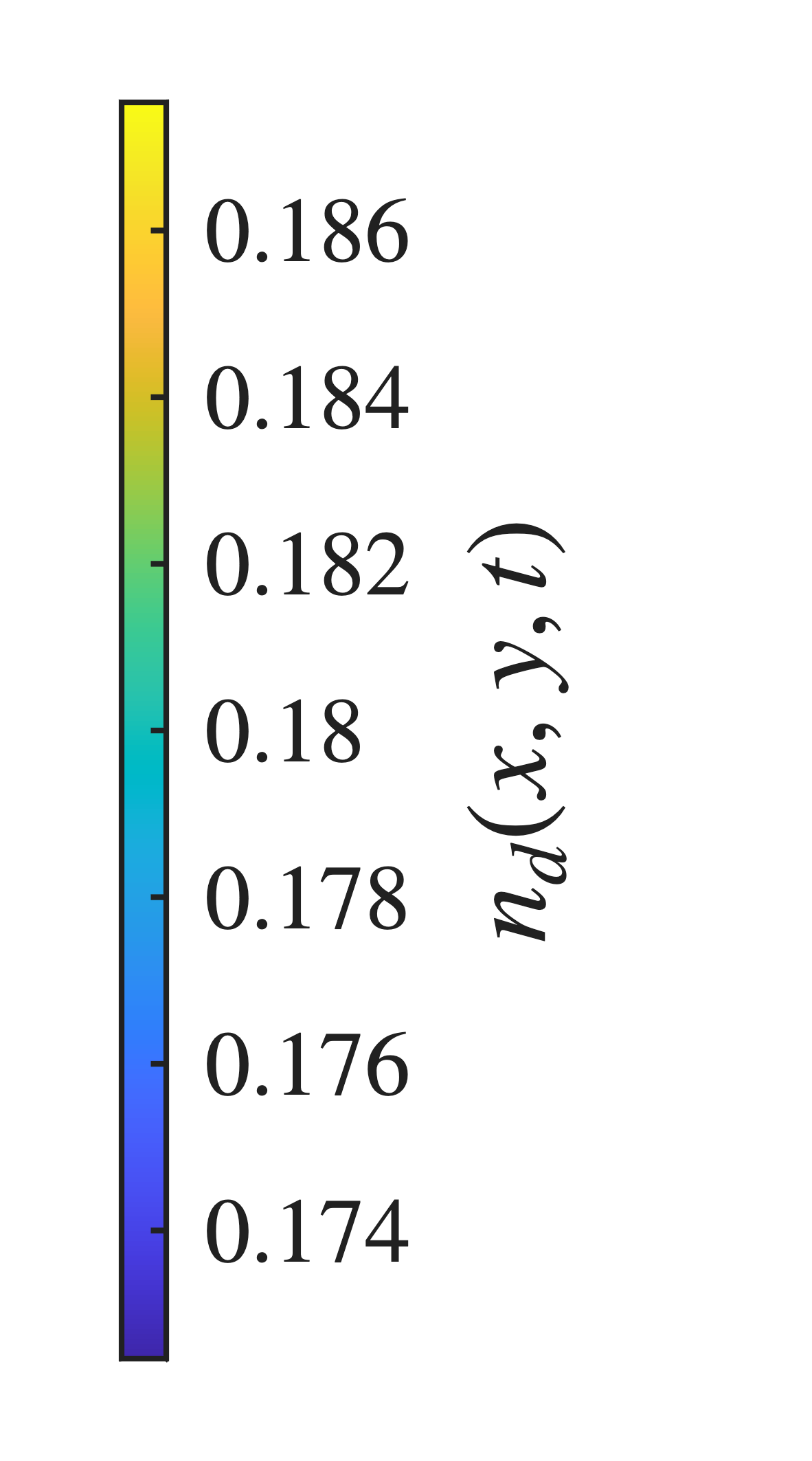}
    \end{minipage}
    \caption{Evolution of the same small anti-phase perturbation in (a) the damped and (b) the unstable parameter regime. The perturbation is progressively damped in the first case and amplified in the second. All plots use the same color scale for $n_d$.}
    \label{fig:numerical_stability_maps}
\end{figure}

\begin{figure}[htbp]
    \centering
    \begin{minipage}[c]{0.035\textwidth}
        \centering
        \rotatebox{90}{$A_h(t)/A_h(0)$}
    \end{minipage}
    \hspace{-0.5mm}
    \begin{minipage}[c]{0.83\textwidth}
        \centering
        \includegraphics[width=\linewidth]{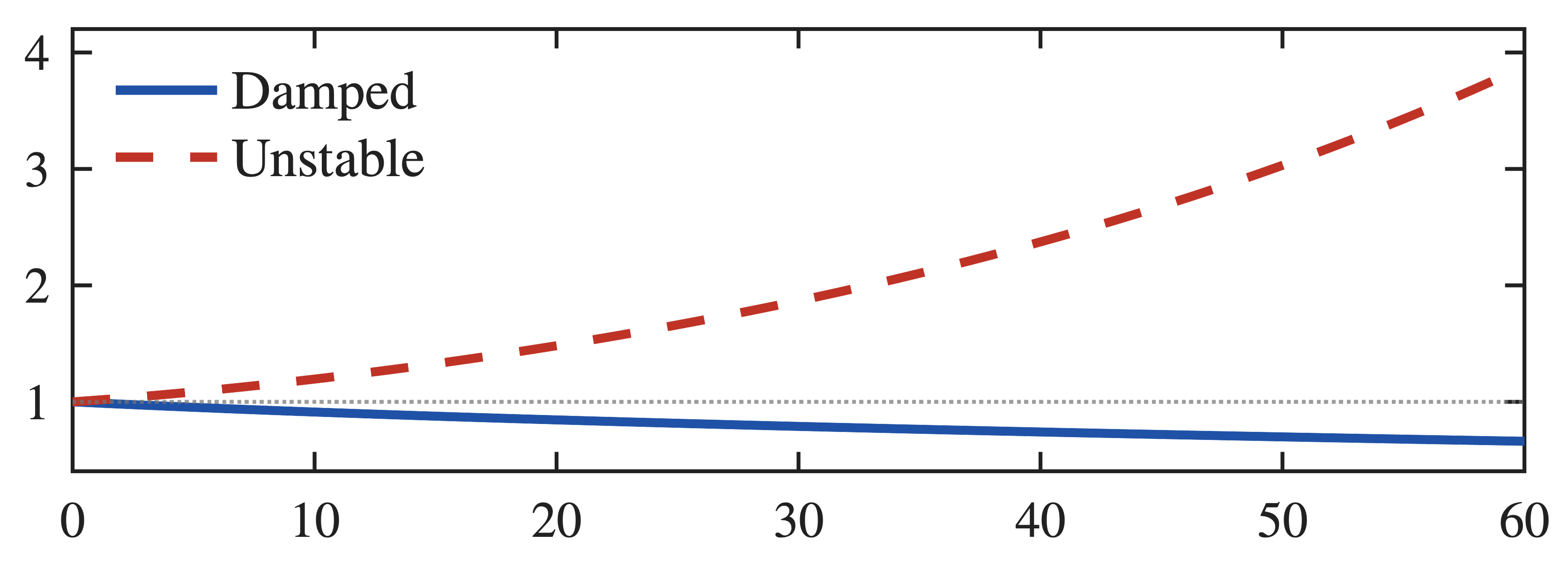}
 
        \vspace{-1mm}
        Time $t$
    \end{minipage}
    \caption{Normalized structural perturbation amplitude $A_h(t)/A_h(0)$ in the damped and unstable regimes, where $A_h(t)$ is the discrete $L^2$ norm of $(n_d-\bar n_d,\,n_n-\bar n_n)$ with spatial means $\bar n_j$. Values below one indicate damping, values above one amplification.}
    \label{fig:numerical_stability_amplitude}
\end{figure}

Finally, Figures~\ref{fig:numerical_stability_maps} and~\ref{fig:numerical_stability_amplitude} illustrate the structural instability mechanism identified in Theorem~\ref{StabilityAnalysis}. The same small anti-phase perturbation is evolved in two parameter regimes. 
When the structural quadratic form is positive along the selected direction, the perturbation is damped,  whereas for a negative value it is amplified, and develops a nonhomogeneous spatial profile. This numerical behavior is consistent with the instability criterion derived in the linear stability analysis. 
 
\section{Discussion}
\label{sec:discussion}

The cross-diffusion model derived in this paper describes the network development during pancreatic morphogenesis on a coarse scale and abstracts from many known, and some expected, processes on the cellular scale. This abstraction is inherent in the passage from the stochastic motion of individual tips to a deterministic description in terms of densities, through the strong-friction and mean-field limits of Section~\ref{sec:modeling}. 
We proved the global existence of weak solutions by entropy methods, under both hypotheses H1 and H2, and the linear stability analysis shows that sufficiently strong nonlocal attraction destabilizes homogeneous states, which indicates the ability of the system to form patterns.
The simulations, however, do not produce sharp network structures: the deposited fractions $n_d$ and $n_n$ remain smooth, diffuse distributions, and the branched structure in Figure~\ref{fig:morphogenesis} is the prescribed vascular scaffold.

We see several reasons for this. 
First, the model describes densities, that is, averages over many tips. A single tip leaves a thin trail, but the averaged deposit has the width of the tip cloud, and branching and anastomosis act as rates rather than as events that create or connect individual branches. The topology of a network is a property of individual realizations and is lost in a mean-field description: in individual-based simulations, networks emerge as the trails of single tips \cite{FLC2023}, and Anderson and Chaplain obtained capillary networks only from a discrete version of their continuum angiogenesis model \cite{AndersonChaplain1998}. 
Second, the structural symmetry-breaking mechanism identified in Theorem~\ref{StabilityAnalysis} relies on sufficiently strong nonlocal attraction. For the parameters of Table~\ref{tab:num_parameters}, no sharp spatial patterns emerge over the simulated time interval; the local reaction--diffusion components do not exhibit a diffusion-driven instability.

The model nevertheless provides a common framework for the two hypotheses on neural guidance. 
In the simulations, H1 and H2 lead to clearly different neural distributions on the same vascular scaffold: under H1, the neural structure develops around the central ductal area, where the endocrine-associated signal is produced, whereas under H2 it develops in the central region of the vascular scaffold. The two hypotheses therefore make distinguishable predictions on the spatial relation between the neural, ductal, and vascular structures.

The simulations cannot prove or disprove any hypothesis on loop formation: the network topology, and in particular the formation and closing of loops observed in \cite{jackson_real_2023}, is not represented in a density description.

To overcome these drawbacks, we see several possible extensions:
In this proof-of-concept, we chose a very simple, coarse structure for the vascular network. Studying smaller-scale processes requires solutions on a much larger domain and a finer grid, such that the predefined vascular network and the two dynamically evolving networks can resemble a real biological network more closely, as well as a mechanism that produces thin structures, for instance a feedback of the tips on the signal.
Hybrid discrete--continuum schemes, in which the discretized equations determine the motion of individual tips \cite{AndersonChaplain1998}, and direct simulations of the individual-based description of Remark~\ref{rem:microscopic} would make it possible to study the influence of stochasticity on the network development. More realistic simulations will also require a better parameter fitting, which is challenging due to the abstract model variables and terms, and tests on initial conditions obtained from experiments. In the longer term, the ultimate goal is to model the simultaneous growth and formation of all three networks under the influence of relevant biological factors while retaining the entropy structure that guarantees the existence of solutions.

\FloatBarrier
\printbibliography

\end{document}